\documentclass[11pt,a4paper]{article}
\usepackage{amsmath,amssymb,mathtools,amsthm}
\usepackage{geometry,enumitem,setspace,microtype}
\usepackage{fancyhdr,xcolor,hyperref}

\allowdisplaybreaks[2]

\newtheorem{theorem}{Theorem}[section]
\newtheorem{lemma}{Lemma}[section]
\numberwithin{equation}{section}
\DeclareMathOperator{\supp}{supp}
\DeclareMathOperator{\diag}{diag}
\newcommand{\dd}{\mathrm{d}}
\newcommand{\ind}{\mathbf{1}}
\newcommand{\step}[2]{\par\noindent\textbf{Step #1. #2.} \ignorespaces}
\newcommand{\point}[2]{\par\noindent\textbf{#1. #2.} \ignorespaces}

\newcommand{\email}[1]{\href{mailto:#1}{#1}}
\newcommand{\doi}[1]{\href{https://doi.org/#1}{doi:#1}}
\newcommand{\DOI}[1]{\href{https://doi.org/#1}{DOI: #1}}
\newcommand{\titlefirst}{Endpoint Estimates for Two-Dimensional}
\newcommand{\titlesecond}{Marcinkiewicz Integral Operators}
\newcommand{\papertitle}{\titlefirst\space\titlesecond}
\newcommand{\paperauthors}{Jiecheng Chen, Yanping Chen, Dashan Fan and Zhengyang Ji}
\definecolor{refblue}{rgb}{0,0,0.55}
\definecolor{urlblue}{rgb}{0,0,0.65}
\hypersetup{
  bookmarksnumbered=true,colorlinks=true,linkcolor=refblue,citecolor=refblue,urlcolor=urlblue,
  pdftitle={\papertitle},pdfauthor={\paperauthors},
  pdfsubject={English translation of the revised Chinese manuscript},
  pdfkeywords={Marcinkiewicz integrals, weak type (1,1), Hardy spaces,
               atomic decomposition, logarithmic integrability}
}
\begin{document}

\begingroup
\centering
{\LARGE\bfseries \titlefirst\\\titlesecond\par}
\vspace{29.475pt}
{\large\makebox[\linewidth][c]{\paperauthors}\par}
\endgroup
\vspace{20.76pt}

\noindent\textbf{Abstract}\quad
For $\Omega\in H^1(S^{n-1})$ and for $\Omega\in L(\log L)^{1/2}(S^{n-1})$,
it is a question of interest whether the Marcinkiewicz integral operator
$\mu_\Omega$ is weakly bounded on $L^1(\mathbb{R}^n)$. In this paper,
we give affirmative answers to both questions in the two-dimensional case $\mathbb{R}^2$.



\section{Introduction and Main Results}\label{sec:1}

The Marcinkiewicz integral originated in the work of Marcinkiewicz in 1938 \cite{ref6}.
In 1958, Stein \cite{ref9} introduced the higher-dimensional Marcinkiewicz integral operator
\[
  \mu_\Omega f(x)=
  \left(\int_0^\infty
    \left|\int_{|y|\le t}\frac{\Omega(y')}{|y|^{n-1}}f(x-y)\,\dd y\right|^2
    \frac{\,\dd t}{t^3}\right)^{1/2},
\]
where $n\ge 2$, $y'=y/|y|$, $\Omega\in L^1(S^{n-1})$, and
$\int_{S^{n-1}}\Omega\,\dd\sigma=0$, and developed a theory of square
functions in that paper. In 1962, Benedek, Calderón, and Panzone \cite{ref1}
established a theory of convolution operators on Banach-space-valued functions,
thereby bringing Marcinkiewicz operators within the scope of Hilbert-space-valued
singular integral operators. Up to that point, studies of Marcinkiewicz integral
operators assumed that $\Omega$ possessed a certain amount of smoothness,
while $\mu_\Omega$ was both $L^p$ bounded ($1<p<+\infty$) and weakly $L^1$ bounded.

In 1972, Walsh \cite{ref12} proved that $\mu_\Omega$ is $L^p$ bounded under the condition
\[
  \Omega\in L(\log L)^{1/r}(\log\log L)^{|1-2/r|}(S^{n-1}),
\]
where $r=\min(p,p')$ and $1<p<+\infty$. He also proved that, when $p=2$,
this condition (namely $L(\log L)^{1/2}$) cannot be weakened to
$L(\log L)^{1/2-\delta}$ for any $\delta>0$. In 2002, Al-Salman, Al-Qassem,
Cheng, and Pan \cite{ref7} further proved that, for every $1<p<+\infty$,
the condition $L(\log L)^{1/2}$ also suffices for the $L^p$ boundedness of
$\mu_\Omega$, and that this condition likewise cannot be weakened to
$L(\log L)^{1/2-\delta}$.

In addition, in 2000, Ding, Fan, and Pan \cite{ref2} proved that
$\Omega\in H^1(S^{n-1})$ also ensures the $L^p$ boundedness of $\mu_\Omega$
($1<p<+\infty$); in 2003, Xu, Chen, and Ying \cite{ref13} gave a different proof
of this result. However, the result cannot be improved to
$\Omega\in H^r(S^{n-1})\cap L^1(S^{n-1})$ with $0<r<1$.
The above studies of the boundedness of Marcinkiewicz integral operators with
rough kernels have mainly concerned strong-type boundedness. The first weak-type
boundedness result at the endpoint $L^1$ was obtained by Fan and Sato \cite{ref3}
in 2001 under the condition $\Omega\in L\log L(S^{n-1})$. Since
\[
  L\log L(S^{n-1})\subsetneq L(\log L)^{1/2}(S^{n-1}),
  \qquad L\log L(S^{n-1})\subsetneq H^1(S^{n-1}),
\]
and since $H^1(S^{n-1})$ and $L(\log L)^{1/2}(S^{n-1})$ do not contain one
another, the following questions arise naturally:
\begin{enumerate}[label=Problem \arabic*:,leftmargin=5em,itemsep=0.2em]
  \item Under the condition $\Omega\in H^1(S^{n-1})$, is $\mu_\Omega$ weakly $L^1$ bounded?
  \item Under the condition $\Omega\in L(\log L)^{1/2}(S^{n-1})$, is $\mu_\Omega$ weakly $L^1$ bounded?
\end{enumerate}

In this paper, we answer Problems 1 and 2 affirmatively in the two-dimensional
case. We prove the following results:
\begin{theorem}\label{thm:1.1}
If $\Omega\in H^1(S^1)$ and $\int_{S^1}\Omega\,\dd\sigma=0$, then
\begin{equation}\label{eq:1.1}
  \|\mu_\Omega f\|_{L^{1,\infty}(\mathbb{R}^2)}
  \le C\|\Omega\|_{H^1(S^1)}\|f\|_{L^1(\mathbb{R}^2)},
\end{equation}
where $C$ is an absolute constant.
\end{theorem}

\begin{theorem}\label{thm:1.2}
If $\Omega\in L(\log^+ L)^{1/2}(S^1)$ and $\int_{S^1}\Omega\,\dd\sigma=0$, then
\begin{equation}\label{eq:1.2}
  \|\mu_\Omega f\|_{L^{1,\infty}(\mathbb{R}^2)}
  \le C\bigl(1+\|\Omega\|_{L(\log^+ L)^{1/2}}\bigr)\|f\|_{L^1(\mathbb{R}^2)},
\end{equation}
where $C$ is an absolute constant.
\end{theorem}

Let $\alpha\ge 0$ and $\Phi_\alpha(u)=u\log^\alpha(e+u)$ for $u\ge 0$.
For a measurable function $\Omega$ on $S^1$, define the Luxemburg norm
\[
  \|\Omega\|_{\mathcal{Z}_\alpha}
  =\inf\left\{\lambda>0:
    \int_{S^1}\frac{|\Omega(p)|}{\lambda}
    \log^\alpha\!\left(e+\frac{|\Omega(p)|}{\lambda}\right)
    \,\dd\sigma(p)\le 1\right\}.
\]
Here $\,\dd\sigma$ is normalized arclength measure, with the convention
$\inf\varnothing=+\infty$. The corresponding Orlicz space is
\[
  \mathcal{Z}_\alpha=L(\log L)^\alpha(S^1)
  =\{\Omega:\|\Omega\|_{\mathcal{Z}_\alpha}<\infty\}.
\]
When $\alpha=0$, $\mathcal{Z}_0=L^1(S^1)$ and
$\|\Omega\|_{\mathcal{Z}_0}=\|\Omega\|_{L^1(S^1)}$.
Section~\ref{sec:5} compares these function classes with $H^1(S^1)$.
We have the following strict continuous embeddings:
\[
  \mathcal{Z}_\beta\subsetneq\mathcal{Z}_\alpha\quad (0\le\alpha<\beta),
  \qquad \mathcal{Z}_1=L\log L\subsetneq H^1(S^1)\subsetneq L^1(S^1).
\]
For every $g\in L^1(S^1)$, $|g|\in H^1(S^1)$ if and only if $g\in L\log L(S^1)$.
Moreover, when $0<\alpha<1$, $H^1(S^1)$ and $\mathcal{Z}_\alpha$ do not contain
one another; indeed, there exist even functions $F,G\in L^1(S^1)$ with vanishing
integrals such that
\begin{equation}\label{eq:1.3}
  F\in H^1(S^1)\setminus\bigcup_{\alpha>0}\mathcal{Z}_\alpha,
  \qquad
  G\in\left(\bigcap_{0\le\alpha<1}\mathcal{Z}_\alpha\right)\setminus H^1(S^1).
\end{equation}
Thus, the conditions in Theorems~\ref{thm:1.1} and~\ref{thm:1.2} do not
contain one another. At the same time, there exists $H\in L^1(S^1)$ with
vanishing integral such that
\begin{equation}\label{eq:1.4}
  H\in\left(\bigcap_{0<p<1}H^p(S^1)\right)
  \cap\left(\bigcap_{0<q<1/2}L(\log L)^q(S^1)\right),
\end{equation}
but $\mu_H$ is not weakly $(1,1)$ bounded. Therefore, the exponents in
Theorems~\ref{thm:1.1} and~\ref{thm:1.2} are optimal in a certain sense.

The paper is organized as follows. Section~\ref{sec:2} presents a special
atomic decomposition of functions in $H^1(S^1)$, together with an estimate
for the good and bad parts of the Calderón--Zygmund decomposition of an
$L^1(\mathbb{R}^2)$ function. Section~\ref{sec:3} combines these estimates
to prove Theorem~\ref{thm:1.1}. Section~\ref{sec:4} proves Theorem~\ref{thm:1.2}.
Section~\ref{sec:5} presents some counterexamples and the
necessary discussion. To clarify the dependence of the constants in the various estimates, we
write $X\lesssim Y$ to mean $X\le CY$, where $C$ is independent of the angular atoms, the
decomposition height, and the truncation parameters. We write $X\asymp Y$ when the inequalities
in both directions hold.

\section{Preliminaries and Lemmas}\label{sec:2}
\subsection{Atomic Decomposition and Square-Sum Estimates}\label{subsec:2.1}

Throughout the paper, unless otherwise stated, we restrict attention to the two-dimensional
case. To construct dyadic grids on the unit circle, we parametrize points of $S^1$ by
$\vartheta(u)=(\cos 2\pi u,\sin 2\pi u)$, where $u\in[0,1]$. We use left-closed, right-open
dyadic intervals in $[0,1)$, with the circular parameter understood modulo $1$, and normalized
measure $\,\dd\sigma(\vartheta(u))=\,\dd u$. All arc lengths are normalized, so that $|I|=\sigma(I)$
and the total length of the circle is $1$. Let $\Omega\in L^1(S^1)$ have vanishing integral.
Up to a constant, which we omit for simplicity, the definition of the Marcinkiewicz integral
can be rewritten as
\begin{equation}\label{eq:2.1}
  A_t^\Omega f(x)=\frac{1}{t}\int_{S^1}\int_0^1
    \Omega(p)f(x-tvp)\,\dd v\,\dd\sigma(p),
  \qquad
  \mu_\Omega f(x)=\left(\int_0^\infty |A_t^\Omega f(x)|^2
    \frac{\,\dd t}{t}\right)^{1/2}.
\end{equation}
Let $\mathcal H=L^2((0,\infty),\,\dd t/t)$ and $T_\Omega f=(A_t^\Omega f)_{t>0}$.
We write $\|g\|_{1,\infty}=\sup_{\lambda>0}\lambda|\{|g|>\lambda\}|$.

A nonconstant atom in $H^1(S^1)$ is supported in an arc $I$, has integral zero, and is bounded in
absolute value by $1/\sigma(I)$; here the whole circle is allowed as the supporting arc. The constant
function $1$ is also regarded as an atom. The $H^1(S^1)$ norm is the infimum of the sums of the
absolute values of the coefficients over all atomic decompositions converging in $L^1$. Throughout,
$|I|=\sigma(I)$ denotes normalized arclength; for a short arc $I_i$ centered at $u_i$, we write
$\delta_i=|I_i|/2$.

\begin{lemma}\label{lem:2.1}
Every $\Omega\in H^1(S^1)$ with mean zero has an atomic decomposition
$\Omega=\sum_i c_i a_i$ converging in $L^1$, where each $a_i$ is an atom,
$c_i>0$, $\sum_i c_i\lesssim\|\Omega\|_{H^1}$, and the decomposition has
the following properties:
\begin{enumerate}[label=(\arabic*)]
  \item There is at most one bounded mean-zero term satisfying $\|a_0\|_\infty\le 1$.
  \item All remaining terms are supported on arcs $I_i$ drawn from two fixed dyadic grids.
    Their normalized half-lengths satisfy $\delta_i\le 1/32$, and the following properties hold:
    \begin{enumerate}[label=(\alph*),leftmargin=2.5em]
      \item The zeroth- and first-order moments vanish:
        \begin{equation}\label{eq:2.2}
          \int_{-\delta_i}^{\delta_i}a_i(p_i(u))u^k\,\dd u=0
          \qquad (k=0,1),
        \end{equation}
        where $e_i=\vartheta(u_i)$, $p_i(u)=\vartheta(u_i+u)$, and $|u|\le\delta_i$.
      \item For every arc $J$,
        \begin{equation}\label{eq:2.3}
          \sum_{i:I_i\subset J}|I_i|\le C|J|,
        \end{equation}
        and the supporting arcs of atoms of a fixed arclength have uniformly bounded overlap.
    \end{enumerate}
\end{enumerate}
\end{lemma}

\begin{proof}
If $\Omega=0$, the empty sum suffices. We therefore assume that $\Omega\ne 0$. The proof consists
of two parts and five steps. We first reduce an arbitrary atomic decomposition to two grids
and then refine the decomposition on each grid. The second part simultaneously produces the
first-order vanishing moments and the arclength estimate in \eqref{eq:2.3}.

\step{1}{Reduction of the supporting arcs to two fixed grids}
The goal is to determine two dyadic grids and normalize the preliminary atomic decomposition of
the $H^1$ function on the unit circle, including its supports and coefficients. In this proof,
we use $x$ for the same normalized circular coordinate, namely $x=u\pmod 1$, so that
$\,\dd\sigma=\,\dd x$. For $\theta=0,1/3$, set
\[
  \mathcal D_\theta=\{[\theta+k2^{-m},\theta+(k+1)2^{-m})\pmod 1:
     m\ge 0,\ 0\le k<2^m\}.
\]
For simplicity of exposition, we shall not distinguish throughout the paper between a
``dyadic arc'' and its corresponding ``dyadic parameter interval''; thus, the family
$\mathcal D_\theta$ of dyadic intervals also denotes the corresponding family of dyadic arcs.
At a fixed scale $s=2^{-m}$, the minimum distance between the endpoints of the two grids is
$s\operatorname{dist}(2m/3,\mathbb Z)=s/3$. If $|I|<1/12$, choose the smallest dyadic
length $s$ strictly greater than $3|I|$; then $s\le 6|I|$. On the grid at scale $s=2^{-m}$, the
arc $I$ cannot meet endpoints from both grids. Consequently, some grid interval $J\supset I$
satisfies $|J|\le 6|I|$.

Choose an atomic decomposition $\Omega=\sum_\nu\lambda_\nu A_\nu$ such that
$\sum_\nu|\lambda_\nu|\le 2\|\Omega\|_{H^1}$. Each atom $A_\nu$ has $L^1$ norm at most $1$,
so the series converges absolutely in $L^1$ and can be integrated term by term. The constant
term vanishes by the mean-zero condition. Let $H$ be the sum of the terms whose supporting
arcs have length at least $1/12$. Then
\[
  \int H=0, \qquad \|H\|_\infty\le 12\sum_\nu|\lambda_\nu|.
\]
For an atom $A_\nu$ supported on a short arc $I_\nu$, if $I_\nu$ is contained in the grid interval
$J_\nu$ selected as above, set
\[
  a_\nu=\frac{|I_\nu|}{|J_\nu|}\operatorname{sgn}(\lambda_\nu)A_\nu,
  \qquad c_\nu=|\lambda_\nu|\frac{|J_\nu|}{|I_\nu|}\le 6|\lambda_\nu|.
\]
This is an atom supported on the grid interval $J_\nu$. After this normalization, the support of
every atom is an interval in one of the two grids, and all coefficients are nonnegative. We
divide the normalized atomic decomposition into two groups according to which of the two
dyadic grids contains the supporting interval, and sum the two groups separately to obtain
$\Omega=H+F^0+F^{1/3}$. We now fix one grid, suppress the superscript, and denote by $A$ the sum
of the coefficients for this group $F$. The total sum of the coefficients over the two grids does
not exceed $12\|\Omega\|_{H^1}$.

\step{2}{Affine projections and their maximal function}
The goal is to prepare two tools for the new atomic decomposition: affine projections will
generate the vanishing moments, and an integrable maximal function will provide uniform size
control. Cut the circle at the left endpoint of the root interval (the root intervals of the two
grids $\mathcal D_0$ and $\mathcal D_{1/3}$ correspond to $[0,1)$ and $[1/3,4/3)$, respectively).
For a grid interval $J$, let $x_J$ be its midpoint, and require the affine polynomial $P_J F$,
that is, a polynomial of degree at most $1$, to satisfy
\[
  \int_J(F-P_J F)=0, \qquad \int_J(y-x_J)(F(y)-P_J F(y))\,\dd y=0.
\]
Since $\int_J(y-x_J)\,\dd y=0$ and $\int_J(y-x_J)^2\,\dd y=|J|^3/12$, solving for the constant
term and the slope gives
\[
  P_J F(x)=\int_J k_J(x,y)F(y)\,\dd y, \qquad
  k_J(x,y)=\frac{1}{|J|}\left(1+12\frac{(x-x_J)(y-x_J)}{|J|^2}\right).
\]
On $J\times J$, we have $|k_J|\le 4/|J|$ and $|\partial_y k_J|\le 6/|J|^2$. In particular,
\[
  \|P_J F\|_{L^\infty(J)}\le 4\langle |F|\rangle_J,
  \qquad |P_J F|\le 4\int_J|F|,\qquad
  \langle v\rangle_J:=\frac{1}{|J|}\int_Jv.
\]
We now define the affine-projection maximal function
\[
  U(x)=U_F(x)=\sup_{J\ni x}\|P_J F\|_{L^\infty(J)}.
\]
It satisfies $\int U\le 7A$. Indeed, for an atom $a$ supported on a grid interval $I$, if a grid
interval $J$ is disjoint from $I$, then $P_J a=0$. If $J\subset I$, then $|P_J a(x)|\le 4/|I|$.
If $J\supsetneq I$, since $\int a=0$, we have
\[
  |P_J a(x)|=\left|\int_I[k_J(x,y)-k_J(x,x_I)]a(y)\,\dd y\right|
  \le \frac{3|I|}{|J|^2},\qquad x\in J.
\]
The two grids are treated separately here; intersecting intervals in the same grid must be nested.
Therefore,
\[
  U_a\le \frac{4}{|I|}\ind_I+3\sum_{J\supsetneq I}\frac{|I|}{|J|^2}\ind_J,
  \qquad \int U_a\le 4+3\sum_{m\ge 1}2^{-m}\le 7.
\]
Projecting term by term and then taking the supremum yields $\int U_F\le 7A$. Moreover,
$|\langle F\rangle_J|=|\langle P_J F\rangle_J|\le\|P_J F\|_\infty$, so the differentiation theorem
gives $|F|\le U$ almost everywhere.

\step{3}{Stopping intervals and local remainders}
The goal is to use the affine projections and maximal function from Step 2, starting from an
existing atomic decomposition of the $H^1$ function, to form local remainders with vanishing
zeroth- and first-order moments and uniform size control. We first select the family of intervals
supporting the new atoms so that it has the sparsity property. Let $g=\sqrt U$, so that $g\in L^2$.
Starting from the root interval $R$, write $\mathcal S_0=\{R\}$ for the family of generation $0$.
For a selected interval $I\in\mathcal S_0$, let $\operatorname{ch}(I)$ consist of all maximal
proper subintervals $J$ satisfying $\langle g\rangle_J>2\langle g\rangle_I$. Let
$\mathcal S_1=\bigcup_{I\in\mathcal S_0}\operatorname{ch}(I)$ be the family of generation $1$.
Continuing inductively in this manner gives $\{\mathcal S_m\}_{m\ge 0}$.
Set $\mathcal S=\bigcup_{m\ge 0}\mathcal S_m$; then $\mathcal S$ is sparse.

Indeed, by construction, if $\langle g\rangle_I=0$, then $g=0$ almost everywhere on $I$, and
no further subdivision occurs. Otherwise, disjointness gives
\[
  2\langle g\rangle_I\sum_{J\in\operatorname{ch}(I)}|J|
  \le\sum_{J\in\operatorname{ch}(I)}\int_Jg
  \le\int_Ig=|I|\langle g\rangle_I.
\]
Thus $E_I=I\setminus\bigcup_{J\in\operatorname{ch}(I)}J$ satisfies $|E_I|\ge |I|/2$.
Moreover, the dyadic parent $\widehat J$ of each $J$ does not exceed the threshold, and hence
$\langle g\rangle_J\le 2\langle g\rangle_{\widehat J}\le 4\langle g\rangle_I$.
On $E_I$, the averages over all grid intervals containing the point and contained in $I$ are
at most $2\langle g\rangle_I$. The differentiation theorem then gives $g\le 2\langle g\rangle_I$
almost everywhere on $E_I$.

Now write $R_I=(F-P_I F)\ind_I$ and define
\[
  w_I=R_I-\sum_{J\in\operatorname{ch}(I)}R_J
     =(F-P_I F)\ind_{E_I}+\sum_{J\in\operatorname{ch}(I)}(P_J F-P_I F)\ind_J.
\]
Since $\|R_J\|_1\le 5\int_J|F|$, term-by-term integration is valid for every affine polynomial $p$.
The two moment conditions for the projections give
\[
  \int_I pw_I=\int_I p(F-P_I F)
    -\sum_{J\in\operatorname{ch}(I)}\int_J p(F-P_J F)=0.
\]
For every grid interval $J$, $g\ge\|P_J F\|_\infty^{1/2}$ on $J$, so
$\|P_J F\|_\infty\le\langle g\rangle_J^2$. Using $|F|\le g^2$ on $E_I$ and the parent-child
average estimate on $J\in\operatorname{ch}(I)$, we obtain, respectively,
\[
  |w_I|\le (4+1)\langle g\rangle_I^2\quad\text{on }E_I,
  \qquad |w_I|\le (16+1)\langle g\rangle_I^2\quad\text{on }J.
\]

\step{4}{The coefficient sum, arclength sum, and limit}
Consider $\mathcal S$ defined in Step 3 and $\{E_I\}_{I\in\mathcal S}$. The sets $E_I$ are
pairwise disjoint, because every descendant lies in the portion already removed from its
ancestor. Therefore, for every measurable set $V$,
\[
  \sum_{\substack{I\in\mathcal S\\I\subset V}}|I|
  \le 2\sum_{\substack{I\in\mathcal S\\I\subset V}}|E_I|\le 2|V|.
\]
Let $M_d g(x)=\sup_{J\ni x}\langle |g|\rangle_J$. To make the control of the coefficient sum
explicit, we first compute with the maximal function $M_{d,n}$ truncated to the first $n$
generations. The decomposition of the level set into maximal intervals gives
$t|\{M_{d,n}g>t\}|\le\int_{\{M_{d,n}g>t\}}g$. Hence
\[
  \|M_{d,n}g\|_2^2
  =2\int_0^\infty t|\{M_{d,n}g>t\}|\,\dd t
  \le 2\int gM_{d,n}g\le 2\|g\|_2\|M_{d,n}g\|_2.
\]
Letting $n\to\infty$, monotone convergence yields $\|M_d g\|_2\le 2\|g\|_2$. Consequently,
\[
  \sum_{I\in\mathcal S}|I|\langle g\rangle_I^2
  \le 2\sum_{I\in\mathcal S}\int_{E_I}(M_d g)^2\le 8\int U\lesssim A.
\]
Set $c_I=17|I|\langle g\rangle_I^2$; when $w_I\ne 0$, $a_I=w_I/c_I$ is the required atom.
Let $\mathcal S_m$ be the $m$th generation, with the root interval in generation $0$.
Successive substitution into the remainder identity gives
\[
  F=P_R F+\sum_{k=0}^{m-1}\sum_{I\in\mathcal S_k}w_I+\sum_{I\in\mathcal S_m}R_I.
\]
The $L^1$ norm of the last term is at most $5\int_{V_m}|F|$, where
$V_m=\bigcup_{I\in\mathcal S_m} I$ and $|V_m|\le 2^{-m}$.
Absolute continuity of the integral shows that this term tends to zero. Summability of the
coefficients also implies that the atomic series converges absolutely in $L^1$. Thus the
following identity holds in the $L^1$ sense:
\[
  F=P_R F+\sum_{k=0}^\infty\sum_{I\in\mathcal S_k}c_I a_I.
\]

\step{5}{Combining the long-arc terms}
The goal is to combine the various remainder terms treated separately above into a single
bounded function, thereby obtaining the complete new atomic decomposition satisfying all the
requirements of the lemma. Each $F$ has mean zero, so $P_R F=0$; the estimate
$\|P_R F\|_\infty\le 4\|F\|_1$ is used for a general function. A supporting arc whose normalized
half-length is greater than $1/32$ satisfies $\sigma(I)>1/16$, and the corresponding atom is
uniformly bounded by $16$. Adding the two root projections, the long-arc terms, and $H$ gives
a mean-zero function $H'$ with $\|H'\|_\infty\lesssim\|\Omega\|_{H^1}$. If $H'$ is nonzero, set
$c_0=\|H'\|_\infty$ and $a_0=H'/c_0$. In local coordinates on each remaining short arc, $u=x-x_I$,
so taking $p=1$ and $p=x-x_I$ gives the two vanishing moments in \eqref{eq:2.2}. The arclength
sum estimate above has already been expressed in normalized length.

We use $i=0$ to label the possible bounded term and adopt the conventions $\delta_0=1$ and
$e_0=(1,0)$. This convention does not require the zeroth- and first-order moments of $a_0$ to
vanish simultaneously; $a_0$ itself has mean zero. The half-lengths of all remaining terms
belong to a fixed dyadic sequence.
\end{proof}

Set
\begin{equation}\label{eq:2.4}
  a(v)=\int_0^1 e^{-2\pi i v u}\,\dd u,\qquad
  m_\Omega(t,\xi)=\int_{S^1}\Omega(p)a(t\xi\cdot p)\,\dd\sigma(p).
\end{equation}

\begin{lemma}\label{lem:2.2}
For any finite subfamily from Lemma~\ref{lem:2.1} and any $h_i\in L^2(\mathbb R^2)$,
\begin{equation}\label{eq:2.5}
  \left\|\sum_i T_{a_i}h_i\right\|_{L_x^2(\mathcal H)}^2\lesssim\sum_i\|h_i\|_2^2.
\end{equation}
\end{lemma}

\begin{proof}
For each $t>0$, $A_t^{a_i}$ is convolution with a finite measure and hence has $L^2$ operator
norm at most $\|a_i\|_1\le 1$. Applying the Fourier transform formula for translations first to
Schwartz functions and then extending to $L^2$ by density, we obtain
$\mathcal F(A_t^{a_i}h_i)(\xi)=m_{a_i}(t,\xi)\widehat h_i(\xi)$.
At $\xi=0$, the multiplier vanishes because the atom has mean zero. We now assume that
$\xi\ne 0$ and write
\[
  e=\xi/|\xi|,\qquad \Delta=\delta_i,\qquad s=t|\xi|\Delta,\qquad
  D_i=|e\cdot e_i|/\Delta.
\]
In this proof, $s$ is a positive real number; in the next subsection, $s$ will again denote an
integer scale difference.

\step{1}{A single multiplier}
By \eqref{eq:2.4}, $|a|\le 1$ and $|a'|\le\int_0^1 2\pi u\,\dd u=\pi$. When $v\ne 0$,
\[
  a(v)=\frac{1-e^{-2\pi iv}}{2\pi iv},\qquad
  a'(v)=\frac{e^{-2\pi iv}}{v}-\frac{1-e^{-2\pi iv}}{2\pi iv^2}.
\]
Combining the cases $|v|\le 1$ and $|v|>1$ gives $|a(v)|+|a'(v)|\lesssim(1+|v|)^{-1}$.
Since $\int a_i=0$,
\[
  m_{a_i}(t,\xi)=\int a_i(p)\bigl[a(t|\xi|e\cdot p)-a(t|\xi|e\cdot e_i)\bigr]\,\dd\sigma(p).
\]
If $i\ne 0$, then $|p-e_i|\le 2\pi\Delta$; if $i=0$, then $|p-e_0|\le 2=2\Delta$.
Thus, in both cases, $|m_{a_i}|\lesssim s$.

Set $H_*=16\pi$. If $D_i\ge H_*$, then necessarily $i\ne 0$. The difference between the two
arguments is at most $2\pi s$, and the absolute value of the second argument is $sD_i$. Hence
every point on the segment joining them has absolute value at least
$s(D_i-2\pi)\ge (7/8)sD_i$. Using the derivative estimate to control the difference and the size
estimate for $a$ alone to control the original integral, we obtain
\[
  |m_{a_i}|\lesssim\frac{s}{1+sD_i},
  \qquad |m_{a_i}|\lesssim\frac{1}{1+sD_i}.
\]
In particular, $|m_{a_i}|\lesssim\min\{s,D_i^{-1},(sD_i)^{-1}\}$.

If $D_i<H_*$ and $s>1$, set $w(p)=|e\cdot p|/\Delta$. For $0<z\le 1$,
$\sigma\{|e\cdot p|\le z\}=2\arcsin(z)/\pi\le z$, and the same upper bound remains valid
for $z>1$. Since $\|a_i\|_\infty\lesssim\Delta^{-1}$,
\[
  \int_{w\le u}|a_i|\,\dd\sigma\lesssim\min(1,u).
\]
On the support, $w\le H_*+2\pi=18\pi$, and this also holds for $i=0$. We use $|a|\le 1$
where $w\le s^{-1}$, and $|a|\lesssim 2^{-k}$ where $2^k/s<w\le 2^{k+1}/s$. Therefore,
\[
  |m_{a_i}|\lesssim s^{-1}+\sum_{0\le k\le\log_2(18\pi s)}2^{-k}\frac{2^{k+1}}{s}
    \lesssim\frac{1+\log s}{s}.
\]

\step{2}{Directional summation at a fixed width}
Within each grid, centers of arcs of the same width are separated by at least $2\Delta$.
If $H\Delta<1$, the set $|e\cdot p|\le H\Delta$ consists of two arcs of total normalized
length $2\arcsin(H\Delta)/\pi\lesssim H\Delta$. If $H\Delta\ge 1$, the total number of
centers on the whole circle is also at most $C/\Delta\le CH$. Thus, for $H\ge 1$,
\[
  \#\{i:\delta_i=\Delta,\ D_i\le H\}\lesssim H.
\]
There is only one index of width $1$. In what follows, $H$ takes the values
$H_*,2H_*,4H_*,\ldots$. When $s\le 1$, the contribution from $D_i<H_*$ is $O(s^2)$.
Grouping the remaining terms according to $H\le D_i<2H$ gives
\[
  \sum_{\delta_i=\Delta}|m_{a_i}|^2
  \lesssim s^2+s^2\sum_{H_*\le H\le s^{-1}}H
  +\sum_{H>s^{-1},\ H\ge H_*}H^{-1}\lesssim s.
\]
Here the first geometric sum is at most $2/s$, and the second is at most $2s$. When $s>1$,
the resulting upper bound is
\[
  C\frac{(1+\log s)^2}{s^2}+\frac{C}{s^2}\sum_{H\ge H_*}H^{-1}
  \lesssim\frac{(1+\log s)^2}{s^2}.
\]
Therefore, if we define $B(s)=\sqrt s$ for $s\le 1$ and $B(s)=(1+\log s)/s$ for $s>1$, the
square root of the above square sum is at most $CB(s)$.

\step{3}{Summation over widths and integration in time}
Write $B_\Delta=B(t|\xi|\Delta)$ and
$H_\Delta^2=\sum_{\delta_i=\Delta}|\widehat h_i(\xi)|^2$. We first apply the Cauchy--Schwarz
inequality within each fixed width $\Delta$, and then write $B_\Delta^2$ as a product of two
factors $B_\Delta$, obtaining
\[
  \left|\sum_i m_{a_i}\widehat h_i\right|^2
  \lesssim \sum_\Delta B_\Delta^2 H_\Delta^2
  \le \left(\sum_\Delta B_\Delta\right)\left(\sum_\Delta B_\Delta H_\Delta^2\right).
\]
Apart from the single width $1$, the numbers $t|\xi|\Delta$ lie on the same dyadic sequence.
Each interval $[2^k,2^{k+1})$ contains at most one such number, so
\[
  \sum_\Delta B_\Delta\lesssim 1+\sum_{k<0}2^{k/2}+\sum_{k\ge 0}(1+k)2^{-k}\lesssim 1.
\]
On the other hand, the substitution $s=t|\xi|\Delta$ gives
\[
  \int_0^\infty B_\Delta\frac{\,\dd t}{t}=\int_0^1s^{-1/2}\,\dd s
  +\int_1^\infty\frac{1+\log s}{s^2}\,\dd s=4.
\]
Applying Plancherel's theorem for each $t$ and then Tonelli's theorem to interchange the integrals,
we obtain
\[
  \left\|\sum_i T_{a_i}h_i\right\|_{L_x^2(\mathcal H)}^2
  =\int_{\mathbb R^2}\int_0^\infty\left|\sum_i m_{a_i}\widehat h_i\right|^2
      \frac{\,\dd t}{t}\,\dd\xi
  \lesssim \int_{\mathbb R^2}\sum_\Delta H_\Delta^2\,\dd\xi=\sum_i\|h_i\|_2^2.
\]
This proves \eqref{eq:2.5}. Only the mean-zero property, size, and separation at equal scales of
the angular atoms have been used.
\end{proof}

\subsection{Correlation Kernel Estimates for Two Rays}\label{subsec:2.2}

In \eqref{eq:2.1}, set $r=tv$ and then $z=rp$. Since
$\,\dd z=2\pi r\,\dd r\,\dd\sigma(p)$, we have
\[
  A_t^a f(x)=\frac1t\int_{S^1}\int_0^t a(p)f(x-rp)\,\dd r\,\dd\sigma(p)
  =\int_{|z|<t}\frac{a(z/|z|)}{2\pi t|z|}f(x-z)\,\dd z.
\]
For $r>0$, let $v_r(t)=(r/t)\ind_{\{t>r\}}$. Choose
$0\le\zeta\in C_c^\infty((1/2,2))$ such that
$\sum_j\zeta(2^{-j}r)=1$ for every $r>0$. Write
\[
  K_{j,i}(z,t)=\frac{a_i(z/|z|)}{2\pi|z|^2}\zeta(2^{-j}|z|)v_{|z|}(t),
  \qquad T_{a_i}f=\sum_j K_{j,i}*f.
\]
Fix an integer $s\ge1$, and let $\rho=2^{-s}$ and
$\varepsilon=\rho^{1/12}$. Replace $v_r$ in the kernel by the mollified
function defined below, and denote the resulting kernel by $K_{j,i}^\varepsilon$:
\[
  v_r^\varepsilon=\int_{\mathbb R}\phi_\varepsilon(z)v_{re^z}\,\dd z,
  \qquad \phi_\varepsilon(z)=\varepsilon^{-1}\phi(z/\varepsilon),
\]
where $\phi\in C_c^\infty((-1,1))$ is nonnegative and has integral $1$.
The inner product in the time variable can be computed directly:
\[
  \langle v_r,v_u\rangle_{\mathcal H}
  =\int_{\max(r,u)}^\infty ru\,t^{-3}\,\dd t
  =\frac{\min(r,u)}{2\max(r,u)},
  \qquad \|v_r\|_{\mathcal H}^2=\frac12.
\]
Hence $\|v_r-v_{re^z}\|_{\mathcal H}^2=1-e^{-|z|}\le |z|$.
By the integral triangle inequality,
\[
  \|v_r-v_r^\varepsilon\|_{\mathcal H}
  \le\int\phi_\varepsilon(z)|z|^{1/2}\,\dd z\le\sqrt{\varepsilon}.
\]
Integrating in polar coordinates in the spatial variable gives the upper bound
\[
  \sqrt{\varepsilon}\,\|a_i\|_1\int_0^\infty\zeta(2^{-j}r)\,\dd r/r.
\]
The last integral is independent of $j$, and therefore
\begin{equation}\label{eq:2.6}
  \|K_{j,i}-K_{j,i}^\varepsilon\|_{L_x^1(\mathcal H)}
  \lesssim\sqrt{\varepsilon}\,\|a_i\|_1.
\end{equation}

For $h\in\mathbb Z$, write
\[
  J_{j,h}=[2^{j+h},2^{j+h+1}),\qquad h_+=\max(h,0),
  \qquad D_h=2^{-2h_+},
\]
and, for the currently selected $j,s,h$, set $L_i=\ind_{J_{j,h}}K_{j,i}^\varepsilon$.
These kernels vanish identically when $h<-4$. Indeed, on the annular support,
$re^z>2^{j-1}e^{-1}$, whereas $t<2^{j-4}$ when $h<-4$, so all
$v_{re^z}(t)$ vanish. For fixed $j,i$, since
$\|v_r^\varepsilon\|_{\mathcal H}\le1/\sqrt2$, $a_i$ is bounded,
and the annulus stays away from the origin, both the original kernel and
the mollified kernel belong to $L_x^1(\mathcal H)\cap L_x^2(\mathcal H)$.

Let $B_i=O_i\diag(1,\delta_i)$, where $O_i$ is the rotation taking
$(1,0)$ to $e_i$, and take $B_0$ to be the identity. Write
\begin{equation}\label{eq:2.7}
  d_{il}=(2\pi)^{-1}\arccos |e_i\cdot e_l|,\qquad
  P_{il}=\frac{\delta_i}{\delta_l}\left(1+\frac{d_{il}}{\delta_l}\right)^{-2}.
\end{equation}

\begin{lemma}\label{lem:2.3}
Let $0<\rho\le1/2$ and $0<\varepsilon\le1$, and let
$b=\sum_Q b_Q\in L^1(\mathbb R^2)$, where the $Q$ are pairwise disjoint
squares of side length $\rho$, with $\supp b_Q\subset Q$,
$\int b_Q=0$, and $\|b_Q\|_1\le\Lambda|Q|$.
For $p,q\in S^1$, suppose that the support of $W_{p,q}(r,u)$ is contained
in a fixed square $[c,C]^2$ (independent of $p,q,\rho,\varepsilon$),
that it is jointly measurable in the four variables, and that, uniformly
for almost every $(p,q)$,
\[
  |W_{p,q}|\le D,\qquad |\nabla_{r,u}W_{p,q}|\le D/\varepsilon.
\]
Assume that these functions, extended by zero to $\mathbb R^2$, belong
to $C^1$. Let $U$ be the pushforward of the finite complex measure
$W_{p,q}\,\dd r\,\dd u\,\dd\sigma(p)\,\dd\sigma(q)$ under the map
$\Phi:S^1\times S^1\times(0,\infty)^2\to\mathbb R^2$, where
$\Phi(p,q,r,u)=rp-uq$; that is,
\[
  U(E)=\int_{\Phi^{-1}(E)} W_{p,q}(r,u)\,\dd r\,\dd u\,\dd\sigma(p)\,\dd\sigma(q),
  \qquad E\subset\mathbb R^2.
\]
Then $U$ has an integrable density; that is, there exists
$m\in L^1(\mathbb R^2)$ such that $U(E)=\int_E m(z)\,\dd z$, and
\begin{equation}\label{eq:2.8}
  \|U*b\|_\infty=\|m*b\|_\infty\lesssim D\Lambda\sqrt{\rho}/\varepsilon.
\end{equation}
The implicit constant depends only on $[c,C]^2$.
\end{lemma}

\begin{proof}
Let $\eta=\sqrt{\rho}$, and split into the two parts $d=|\det(p,q)|\le\eta$
and $d>\eta$. We first prove the estimate for finitely many $b_Q$.
The calculations below also show that the pushforward measure has a density.
We use the same letter for a measure and its density.

\step{1}{The small-determinant region}
Fix $p,r$, and make the change of variables $z=rp-uq$. Except at
$z=rp$, we have $u=|rp-z|$ and $q=(rp-z)/|rp-z|$, and
$\,\dd u\,\dd\sigma(q)=\,\dd z/(2\pi u)$. For fixed $p$, the density of
this part is
\[
  H_p(z)=\int_c^C\frac{W_{p,q}(r,|rp-z|)}{2\pi|rp-z|}
  \ind_{\{|\det(p,q)|\le\eta\}}\,\dd r,\qquad q=\frac{rp-z}{|rp-z|}.
\]
The integrand is taken to be zero when $|rp-z|\notin[c,C]$, so there is
no need to define $q$ at $z=rp$. Thus $|H_p|\lesssim D$.
If the integrand is nonzero, then $|z|\le2C$ and
$|z\cdot p^\perp|=u|\det(p,q)|\le C\eta$. Denote the intersection of
this ball and strip by $S_p$. For fixed $x$, only squares meeting
$x-S_p$ can contribute. They are all contained in the
$\sqrt2\rho$-neighborhood of $x-S_p$, so pairwise disjointness gives
\[
  \sum_{Q\cap(x-S_p)\ne\varnothing}|Q|\lesssim(1+\rho)(\eta+\rho)\lesssim\eta.
\]
Consequently, $|H_p*b(x)|\lesssim D\sum_{Q\cap(x-S_p)\ne\varnothing}
\|b_Q\|_1\lesssim D\Lambda\eta$. Integrating in $p$ does not change the
order of the estimate.

\step{2}{The large-determinant region}
Fix $p,q$, and let $M=(p,-q)$. Then $|\det M|=d$, the cofactors
are bounded, and $\|M^{-1}\|\lesssim d^{-1}$. The change of variables
$z=M(r,u)^T$ gives the density
\[
  H_{p,q}(z)=d^{-1}W_{p,q}(M^{-1}z),\qquad
  \|\nabla H_{p,q}\|_\infty\lesssim D/(\varepsilon d^2).
\]
The $C^1$ condition on the zero extension ensures that this derivative
bound can also be used across the boundary of the support. Let $y_Q$
be the center of the square. Using $\int b_Q=0$, we obtain
\[
  (H_{p,q}*b_Q)(x)=\int_Q[H_{p,q}(x-y)-H_{p,q}(x-y_Q)]b_Q(y)\,\dd y.
\]
The absolute value of the expression in brackets is at most
$CD\rho/(\varepsilon d^2)$. If there is a contribution, then $Q$ meets
$B(x,2C)$, so the total area of these squares is at most
$|B(x,2C+2\rho)|\lesssim1$. Hence $|H_{p,q}*b(x)|\lesssim D\Lambda\rho/(\varepsilon d^2)$.

Write $p=\vartheta(u_p)$ and $q=\vartheta(u_p+v)$, so that
$d=|\sin(2\pi v)|$. Symmetry among the four
quadrants gives
\[
  \int_{d>\eta}\frac{\,\dd\sigma(q)}{d^2}
  =4\int_{\arcsin\eta/(2\pi)}^{1/4}\frac{\,\dd v}{\sin^2(2\pi v)}
  =\frac{2\sqrt{1-\eta^2}}{\pi\eta}\lesssim\eta^{-1}.
\]
Integrating first in $q$ and then in $p$, the sum of the two parts
is at most $CD\Lambda(\eta+\rho/(\varepsilon\eta))\lesssim D\Lambda\sqrt\rho/\varepsilon$.

The same density formulas apply to the nonnegative weight $|W_{p,q}|$.
Denote its pushforward density by $V$. Then
\[
  \|U\|_1\le\|V\|_1\le D(C-c)^2,\qquad \|V\|_1\|b\|_1<\infty.
\]
Thus, applying Tonelli's theorem to the absolute values first justifies
the required interchange of integrals by Fubini's theorem. Since the
supports of the $b_Q$ are disjoint,
\[
  \sum_Q\|b_Q\|_1=\|b\|_1<\infty.
\]
The finite partial sums converge to $b$ in $L^1$, and the corresponding
convolutions converge to $U*b$ in $L^1$. Taking an almost-everywhere
convergent subsequence, the uniform $L^\infty$ bound for the finite sums
passes to the limit, yielding \eqref{eq:2.8}.
\end{proof}

\begin{lemma}\label{lem:2.4}
We use the kernels and notation of this subsection; in particular,
$\rho=2^{-s}$, $s\ge1$, and $\varepsilon=\rho^{1/12}$.
Suppose that $\delta_i\le\delta_l$ and $b_i=\sum_P b_P\in L^1$,
where $P=B_iQ$ are pairwise disjoint rectangles obtained from squares
$Q$ with sides parallel to the coordinate axes and side length $2^j\rho$,
with $\supp b_P\subset P$, $\int b_P=0$, and
$\|b_P\|_1\le\Lambda_i|P|$. Then, for every $b'\in L^1(\mathbb R^2)$,
\begin{equation}\label{eq:2.9}
  \bigl|\langle L_i*b_i,L_l*b'\rangle_{L_x^2(\mathcal H)}\bigr|
  \lesssim D_h\rho^{1/3}\Lambda_i\|b'\|_1 P_{il}.
\end{equation}
The implicit constant depends only on the fixed cutoff functions $\zeta,\phi$,
and is independent of $i,l,j,s,h$ and of the family of rectangles.
\end{lemma}

\begin{proof}
We reduce the inner product to the convolution of a correlation kernel
with $b_i$, and then estimate the $L^\infty$ norm of that convolution.

\step{1}{Simultaneous dilation of space and time}
Write $R=2^j$, and temporarily use $L_i^{[j]}$ to indicate the scale.
Since $v_{Rr}(Rt)=v_r(t)$, the same identity remains valid after
mollification. Also, $J_{j,h}=RJ_{0,h}$, so
\[
  L_i^{[j]}(Rz,Rt)=R^{-2}L_i^{[0]}(z,t),\qquad
  (L_i^{[j]}*b)(Rx,Rt)=(L_i^{[0]}*\widetilde b)(x,t),
\]
where $\widetilde b(x)=b(Rx)$. Each $R^{-1}P=B_i(R^{-1}Q)$ corresponds
to a square of side length $\rho$; the transformed bad function still
has integral zero, and $\|b(R\cdot)\|_1=R^{-2}\|b\|_1\le\Lambda_i|R^{-1}P|$.
The original inner product is $R^2$ times the new one, because
$\,\dd t/t$ is invariant. On the right-hand side, we also have
$\|b'\|_1=R^2\|b'(R\cdot)\|_1$. It therefore suffices to prove the case $j=0$.

\step{2}{The correlation kernel and its pushforward representation}
We adopt the convention that the inner product is linear in the first
variable. By the vector-valued Young inequality, $L_i,L_l\in L_x^2(\mathcal H)$
and $b_i,b'\in L_x^1$ ensure that both convolutions belong to
$L_x^2(\mathcal H)$. We prove that
\begin{equation}\label{eq:2.10}
  U_{il}(z)=\int_{\mathbb R^2}\langle L_i(y+z),L_l(y)\rangle_{\mathcal H}\,\dd y,
  \qquad \langle L_i*b_i,L_l*b'\rangle=\int_{\mathbb R^2}(U_{il}*b_i)b'.
\end{equation}
Indeed, for any $w,w'$, the Cauchy--Schwarz inequality gives
\[
  \int_{\mathbb R^2}\int_0^\infty|L_i(x-w,t)L_l(x-w',t)|
  \frac{\,\dd t}{t}\,\dd x\le\|L_i\|_{L_x^2(\mathcal H)}\|L_l\|_{L_x^2(\mathcal H)}.
\]
Multiplying by $|b_i(w)b'(w')|$ and integrating still gives a finite
quantity. Expanding the two convolutions and applying Fubini's theorem,
set $y=x-w'$, so that $x-w=y+(w'-w)$. The resulting integral equals
$\iint U_{il}(w'-w)b_i(w)b'(w')\,\dd w\,\dd w'$, which gives
\eqref{eq:2.10}. In particular, it suffices to control $\|U_{il}*b_i\|_\infty$.

Take an arbitrary compactly supported continuous function $\chi$.
Setting $y+z=rp$ and $y=uq$, and using two polar-coordinate changes,
we obtain
\[
  \int\chi(z)U_{il}(z)\,\dd z
  =\int_{S^1\times S^1}\int_0^\infty\int_0^\infty
  a_i(p)\overline{a_l(q)}\chi(rp-uq)W_h(r,u)\,\dd r\,\dd u\,\dd\sigma(p)\,\dd\sigma(q),
\]
where
\[
  W_h(r,u)=\frac{\zeta(r)\zeta(u)}{ru}
  \left\langle\ind_{J_{0,h}}v_r^\varepsilon,\ind_{J_{0,h}}v_u^\varepsilon\right\rangle_{\mathcal H}.
\]
The two area elements contribute $(2\pi)^2ru$, which exactly reduces
the denominators $(2\pi)^2r^2u^2$ in the two spatial kernels to $ru$.
This representation allows the angular densities to be merely measurable.

\step{3}{Third-order estimates for the radial weight}
Extend $W_h$ by zero outside the positive quadrant. We prove that,
for $0\le k\le3$,
\begin{equation}\label{eq:2.11}
  \|W_h\|_{C^k(\mathbb R^2)}\lesssim D_h\varepsilon^{-k}.
\end{equation}
Let $x=\log r$, and rewrite the mollification integral using $w=x+z$,
obtaining $v_{e^x}^\varepsilon=\int\phi_\varepsilon(w-x)v_{e^w}\,\dd w$.
Since $\|v_{e^w}\|_{\mathcal H}=1/\sqrt2$, derivatives in $\mathcal H$
can be transferred to the smooth compactly supported function.
Multiplying by the indicator of the time interval gives
\[
  (r\partial_r)^m v_r^\varepsilon
  =(-1)^m\int\phi_\varepsilon^{(m)}(z)\ind_{J_{0,h}}v_{re^z}\,\dd z.
\]
If $1/2\le r\le2$ and $|z|\le1$, write $a=re^z$. When $h\ge0$,
\[
  \|\ind_{J_{0,h}}v_a\|_{\mathcal H}^2\le
  \int_{2^h}^{2^{h+1}}(2e)^2t^{-3}\,\dd t\lesssim2^{-2h}.
\]
When $h<0$, it suffices to use the full time norm. Thus the norm of the
$m$th logarithmic derivative above is at most $C_m2^{-h_+}\varepsilon^{-m}$,
where we use $\|\phi_\varepsilon^{(m)}\|_1=\varepsilon^{-m}\|\phi^{(m)}\|_1$.
Moreover,
\[
  \partial_r^m=r^{-m}\prod_{\nu=0}^{m-1}(r\partial_r-\nu),
\]
which, when $r$ is away from zero, reduces ordinary derivatives to
logarithmic derivatives of various orders. By the product rule, each
term of $\partial_r^a\partial_u^b W_h$ consists of bounded derivatives
of the cutoff functions and an inner product of two time vectors.
The sum of the orders of differentiation of these two vectors is at most
$a+b$, and therefore
\[
  |\partial_r^a\partial_u^b W_h|\lesssim2^{-2h_+}\varepsilon^{-a-b}
  \qquad(a+b\le3).
\]
Since $\zeta$ is compactly supported in $(1/2,2)$, extension by zero
produces no boundary terms.
This proves \eqref{eq:2.11}.

\step{4}{The bounded term and the directional partition}
If $i=0$, the ordering of the widths forces $l=0$, and $P_{00}=1$.
By \eqref{eq:2.11} and $\|a_0\|_\infty\le 1$, we may take $D=CD_h$ and
apply Lemma~\ref{lem:2.3} to the weight
$a_0(p)\overline{a_0(q)}W_h(r,u)$. In this case $B_0$ is the identity,
so \eqref{eq:2.8} applies to $b_i$, which is supported on squares of side
length $\rho$. Pairing with $b'$ according to \eqref{eq:2.10} then gives
\[
  |\langle L_i*b_i,L_l*b'\rangle|
  \lesssim D_h\Lambda_i\|b'\|_1\sqrt{\rho}/\varepsilon.
\]
Since $\sqrt{\rho}/\varepsilon=\rho^{5/12}\le\rho^{1/3}$, this proves
\eqref{eq:2.9} in this case.

Now suppose that $i\ne 0$. Fix the constant $\kappa=16\pi$, write
$b(q)=|\det(e_i,q)|$, and split $U_{il}$ into $U_{il}^{\parallel}$
and $U_{il}^{\perp}$, corresponding respectively to $b(q)\le\kappa\delta_i$
and $b(q)>\kappa\delta_i$. If $\kappa\delta_i\ge 1$, the transverse part is
empty. Here the arc center $e_i$ determines the partition. Thus, for fixed
$q$, all $p$ on the entire thin arc belong to the same part, allowing
\eqref{eq:2.2} to be used in full later.

\step{5}{Nearly parallel or antiparallel directions}
Write $\theta(q)=(2\pi)^{-1}\arccos|e_i\cdot q|\in[0,1/4]$.
Then $b(q)=\sin(2\pi\theta(q))$ and $4\theta(q)\le b(q)\le 2\pi\theta(q)$.
If $l\ne 0$ and $q\in I_l$, the triangle inequality for the normalized
distance between unoriented lines gives
\[
  d_{il}\le\theta(q)+\delta_l\le 4\pi\delta_i+\delta_l
  \le (4\pi+1)\delta_l.
\]
If $l=0$, then $d_{i0}\le 1/4$ and $\delta_0=1$. Hence, whenever this
part contributes, $P_{il}\asymp\delta_i/\delta_l$.

Let $B=B_i$, so that $\det B=\delta_i$. For $p\in I_i$ and $q$ subject to
the restriction, respectively,
\[
  |B^{-1}p|^2=(p\cdot e_i)^2+\delta_i^{-2}(p\cdot e_i^\perp)^2
    \le 1+4\pi^2,\qquad
  |B^{-1}q|^2\le 1+\kappa^2.
\]
Both quantities are also at least $1$. Set
\[
  p'=\frac{Bp}{|Bp|},\quad q'=\frac{Bq}{|Bq|},\quad
  r=\beta_p r',\quad u=\beta_q u',\quad
  \beta_p=|Bp'|,\quad \beta_q=|Bq'|.
\]
The inverse transformation is $p'=B^{-1}p/|B^{-1}p|$, so
$\beta_p=1/|B^{-1}p|$, and similarly $\beta_q=1/|B^{-1}q|$.
On the support under consideration, $\beta_p,\beta_q\asymp 1$,
and $rp-uq=B(r'p'-u'q')$.

To compute the Jacobian factor for the angular variables, let
$p'=\vartheta(v)$, $p=\vartheta(\widetilde v)$, and $w(v)=B\vartheta(v)$.
In a local lift, the derivative of the normalized parameter $\widetilde v$
with respect to $v$ is
\[
  \frac{\,\dd\widetilde v}{\,\dd v}
  =\frac{1}{2\pi}\frac{\det(w,w')}{|w|^2}
  =\frac{1}{2\pi}\frac{\det B\,\det(\vartheta(v),\vartheta'(v))}
                           {|B\vartheta(v)|^2}
  =\frac{\delta_i}{\beta_p^2}.
\]
Thus $\,\dd\sigma(p)=(\delta_i/\beta_p^2)\,\dd\sigma(p')$, and similarly
for the other direction. For fixed angular variables,
$\,\dd r\,\dd u=\beta_p\beta_q\,\dd r'\,\dd u'$. Multiplying these three
factors gives the new weight
\[
  W'_{p',q'}(r',u')
  =\ind_{\{b(q)\le\kappa\delta_i\}}\frac{\delta_i^2}{\beta_p\beta_q}
   a_i(p)\overline{a_l(q)}W_h(\beta_p r',\beta_q u').
\]
Using $\|a_i\|_\infty\lesssim 1/\delta_i$ and
$\|a_l\|_\infty\lesssim 1/\delta_l$ (including $l=0$), we have
\[
  |W'|+\varepsilon|\nabla_{r',u'}W'|\lesssim D_h\frac{\delta_i}{\delta_l}.
\]
The angular cutoff is independent of $r',u'$, and the new radial support
is contained in a fixed compact square. Lemma~\ref{lem:2.3} therefore
applies.

We must also check the joint transformation of the input function and
the measure. Let the new pushforward density be $U'$. The identity for
test functions gives $U'(z')=\delta_i U_{il}^{\parallel}(Bz')$.
Setting $w=Bw'$, we obtain
\[
  (U_{il}^{\parallel}*b_i)(Bx')
  =\delta_i\int U_{il}^{\parallel}(B(x'-w'))b_i(Bw')\,\dd w'
  =(U'*(b_i\circ B))(x').
\]
Each $P=B_iQ$ is transformed back to a square of side length $\rho$, and
\[
  \int_Q b_i(Bw')\,\dd w'=\delta_i^{-1}\int_P b_i=0,\qquad
  \|b_i\circ B\|_1\le\delta_i^{-1}\Lambda_i|P|=\Lambda_i|Q|.
\]
Hence no factor $\delta_i^{-1}$ remains in the convolution. By
\eqref{eq:2.8},
\begin{equation}\label{eq:2.12}
  \|U_{il}^{\parallel}*b_i\|_\infty
  \le CD_h\Lambda_i\frac{\delta_i}{\delta_l}\sqrt{\rho}/\varepsilon.
\end{equation}

\step{6}{Radial coordinates in the transverse directions}
Fix $q$, and write $b=b(q)>\kappa\delta_i$,
$L(\tau)=(p_i(\tau),-q)$, $L(0)=(e_i,-q)$, and
$A_\tau=L(0)^{-1}L(\tau)$. For $|\tau|\le\delta_i$,
\[
  |\det L(\tau)-\det L(0)|\le |p_i(\tau)-e_i|
  \le 2\pi|\tau|\le 2\pi\delta_i<b/8.
\]
In particular, the determinant does not change sign. Let
$z=L(0)y=L(\tau)(r,u)^T$. Then $(r,u)^T=A_\tau^{-1}y$ and
$|\det L(\tau)|=b|\det A_\tau|$. For fixed $\tau,q$, after the original
radial measure is pushed forward, its density with respect to $\,\dd z$ is
\[
  b^{-1}\Phi_\tau(L(0)^{-1}z),\qquad
  \Phi_\tau(y)=|\det A_\tau|^{-1}W_h(A_\tau^{-1}y).
\]
Note that the outer factor $b^{-1}$ belongs to the density. It will be
eliminated below by using the total area of the contributing rectangles.

\step{7}{Differentiation and the use of the two angular vanishing moments}
Since $\|L(0)^{-1}\|\lesssim b^{-1}$,
\[
  \|A_\tau-\mathrm{Id}\|\lesssim|\tau|/b,\qquad
  \|A_\tau'\|+\|A_\tau''\|\lesssim b^{-1},\qquad
  7/8\le\det A_\tau\le 9/8.
\]
By the cofactor formula for the inverse of a two-dimensional matrix,
the norms of $A_\tau$ and $C_\tau=A_\tau^{-1}$ are uniformly bounded.
The supports of the $\Phi_\tau$ are contained in $A_\tau[1/2,2]^2$, and
hence all lie in a fixed ball. Temporarily suppressing the subscript
$\tau$, direct differentiation gives
\[
  C'=-CA'C,\qquad C''=2CA'CA'C-CA''C.
\]
Thus $\|C'\|\lesssim b^{-1}$ and $\|C''\|\lesssim b^{-2}$. Write
$d=\det A=\det L(\tau)/\det L(0)$ and $m=d^{-1}$. Then
$|d'|+|d''|\lesssim b^{-1}$, and
\[
  m'=-d'/d^2,\qquad m''=2(d')^2/d^3-d''/d^2.
\]
This gives $|m'|\lesssim b^{-1}$ and $|m''|\lesssim b^{-2}$.

Set $M=mC^T$ and $Y=Cy$, so that $\nabla_y\Phi_\tau=M\nabla W_h(Y)$.
Differentiating twice with respect to $\tau$ gives, term by term,
\[
  \begin{aligned}
    \partial_\tau^2\nabla_y\Phi_\tau
      &=M''\nabla W_h(Y)+2M'D^2W_h(Y)Y'\\
      &\quad\,\,+M\left\{D^3W_h(Y)[Y',Y']+D^2W_h(Y)Y''\right\}.
  \end{aligned}
\]
Here $D^3W_h[Y',Y']$ denotes the vector obtained by contracting the
third-derivative tensor with the two vectors. In the fixed ball where the
expression can be nonzero, $|Y'|\lesssim b^{-1}$, $|Y''|\lesssim b^{-2}$,
and $\|M^{(k)}\|\lesssim b^{-k}$ ($k=0,1,2$). By \eqref{eq:2.11} and
$\varepsilon\le 1$,
\[
  \|\partial_\tau^2\nabla_y\Phi_\tau\|_\infty
  \lesssim D_h b^{-2}(\varepsilon^{-1}+\varepsilon^{-2}+\varepsilon^{-3})
  \lesssim D_h b^{-2}\varepsilon^{-3}.
\]
Set
\[
  G_q(y)=\int_{-\delta_i}^{\delta_i} a_i(p_i(\tau))\Phi_\tau(y)\,\dd\tau.
\]
For fixed $q$, all required derivatives have uniform upper bounds, so
differentiation with respect to $y$ may be taken under the integral sign.
By \eqref{eq:2.2}, the integrals of both the constant term and the term
linear in $\tau$ vanish. Therefore, in $\nabla G_q$, we may replace
$\nabla_y\Phi_\tau$ by
\[
  \nabla_y\Phi_\tau-\nabla_y\Phi_0
    -\tau\,\partial_\tau\nabla_y\Phi_\tau|_{\tau=0}
  =\tau^2\int_0^1(1-v)\,\partial_\eta^2\nabla_y\Phi_\eta|_{\eta=v\tau}\,\dd v.
\]
Taking the norm of the remainder, multiplying by $|a_i(p_i(\tau))|$,
integrating, and using
\[
  \int_{-\delta_i}^{\delta_i}\tau^2|a_i(p_i(\tau))|\,\dd\tau
  \le\delta_i^2\|a_i\|_1\le\delta_i^2,
\]
we obtain
\begin{equation}\label{eq:2.13}
  \|\nabla G_q\|_\infty\lesssim D_h\varepsilon^{-3}(\delta_i/b)^2.
\end{equation}
Both angular differentiations here act on the smooth radial weight and
the coordinate transformation. No derivatives are taken of $a_i$ or
$a_l$ anywhere in the calculation.

\step{8}{Spatial cancellation on the rectangles}
Let $H_q(z)=b^{-1}G_q(L(0)^{-1}z)$. If $w,w'\in P=B_iQ$, we can write
$w-w'=v_1e_i+v_2\delta_i e_i^\perp$, where $|v_1|,|v_2|\le\sqrt{2}\rho$.
Using $L(0)^{-1}e_i=(1,0)^T$ and $\|L(0)^{-1}\|\lesssim b^{-1}$,
we obtain
\[
  |L(0)^{-1}(w-w')|\le C\rho(1+\delta_i/b)\le C'\rho.
\]
Let $w_P$ be the center of the rectangle. By $\int b_P=0$ and
\eqref{eq:2.13},
\[
  \begin{aligned}
    |H_q*b_P(x)|&\le\int_P|H_q(x-w)-H_q(x-w_P)||b_P(w)|\,\dd w\\
    &\lesssim b^{-1}D_h\varepsilon^{-3}\rho(\delta_i/b)^2\|b_P\|_1.
  \end{aligned}
\]
For fixed $x$, it suffices to sum over those $P$ for which $L(0)^{-1}P$
meets $L(0)^{-1}x-\supp G_q$; denote this family by $\mathcal P_x$.
These images are pairwise disjoint parallelograms of diameter at most
$C'\rho$. Since $\supp G_q$ is contained in a fixed ball, all contributing
images are contained in the $C'\rho$-neighborhood of a translate of that
ball. Consequently, the total area of these images has a uniform constant
bound. Since $|\det L(0)|=b$,
\[
  \sum_{P\in\mathcal P_x}\|b_P\|_1
  \le\Lambda_i b\sum_{P\in\mathcal P_x}|L(0)^{-1}P|\lesssim\Lambda_i b.
\]
Multiplying these two estimates, the factors $b^{-1}$ and $b$ cancel
exactly, and therefore
\[
  |H_q*b_i(x)|\lesssim D_h\Lambda_i\rho\varepsilon^{-3}(\delta_i/b)^2.
\]
For an infinite family of rectangles, first apply the above estimate to
finite subfamilies, and then pass to the limit using the $L^1$
convergence of $b_i$ and the boundedness of $H_q$ for fixed $q$.

\step{9}{Integration over the coarse directions and combination of the estimates}
By the pushforward representation,
$U_{il}^\perp=\int_{b(q)>\kappa\delta_i}\overline{a_l(q)}H_q\,\dd\sigma(q)$.
Thus the required angular factor is
\[
  I_{il}=\int_{b(q)>\kappa\delta_i}
  |a_l(q)|\frac{\delta_i^2}{b(q)^2}\,\dd\sigma(q).
\]
If $\kappa\delta_i\ge 1$, then $I_{il}=0$. Suppose that $\kappa\delta_i<1$.
If $d_{il}\le 20\delta_l$ (including the case $l=0$), the sine-integral
calculation at the end of Lemma~\ref{lem:2.3} gives
\[
  I_{il}\lesssim\frac{\delta_i^2}{\delta_l}
    \int_{b(q)>\kappa\delta_i}\frac{\,\dd\sigma(q)}{b(q)^2}
  \lesssim\frac{\delta_i}{\delta_l}\le 21^2P_{il}.
\]
If $d_{il}>20\delta_l$, then $l\ne 0$, and
$\theta(q)\ge d_{il}-\delta_l\ge 19d_{il}/20$ when $q\in I_l$. Using
$b(q)=\sin(2\pi\theta(q))\ge 4\theta(q)$ and $\|a_l\|_1\le 1$, we obtain
\[
  I_{il}\lesssim\frac{\delta_i^2}{d_{il}^2}
  \le\frac{\delta_i\delta_l}{d_{il}^2}
  \lesssim\frac{\delta_i\delta_l}{(\delta_l+d_{il})^2}=P_{il}.
\]
Combining \eqref{eq:2.12} with the comparison for $P_{il}$ in Step~5 gives
\[
  \|U_{il}*b_i\|_\infty
  \lesssim D_h\Lambda_i P_{il}
        \left(\frac{\sqrt{\rho}}{\varepsilon}+\rho\varepsilon^{-3}\right)
  =D_h\Lambda_i P_{il}(\rho^{5/12}+\rho^{3/4})
  \lesssim D_h\Lambda_i P_{il}\rho^{1/3}.
\]
Finally, using the $L^\infty$--$L^1$ pairing estimate in
\eqref{eq:2.10} and restoring the scale $2^j$, we obtain \eqref{eq:2.9}.
\end{proof}

\subsection{Passage to the Limit on Compact Time Intervals}\label{subsec:2.3}

We now give the convergence argument that will be used in both the
spatial decomposition and the angular series. For $a\in L^1(S^1)$,
define the averaging operator $A_t^a$ by \eqref{eq:2.1}.

\begin{lemma}\label{lem:2.5}
Suppose that $\sum_{k\in\mathbb Z}\|b_k\|_1<\infty$ and $b=\sum_k b_k$.
Then, on every interval $[u,v]\subset(0,\infty)$, the series
$\sum_{j,k}K_{j,a}*b_k$ converges absolutely in $L^1(\,\dd x\,\dd t/t)$,
and its sum is $A_t^ab$. Moreover, if $a_n\to a$ in $L^1(S^1)$ and
$f\in L^1(\mathbb R^2)$, then $A_t^{a_n}f\to A_t^af$ in the same
function space.
\end{lemma}

\begin{proof}
For fixed $t$, the identity $v_r(t)=(r/t)\ind_{\{r<t\}}$ and the
polar-coordinate formula give
\[
  \|K_{j,a}(\cdot,t)\|_1=\frac{\|a\|_1}{t}\int_0^t\zeta(2^{-j}r)\,\dd r.
\]
Since $\zeta\ge 0$, Tonelli's theorem and the partition of unity give
$\sum_j\|K_{j,a}(\cdot,t)\|_1=\|a\|_1$. By Young's inequality,
\[
  \begin{aligned}
    \sum_{j,k}\int_u^v\|(K_{j,a}*b_k)(\cdot,t)\|_1\frac{\,\dd t}{t}
    &\le\sum_{j,k}\int_u^v\|K_{j,a}(\cdot,t)\|_1\|b_k\|_1\frac{\,\dd t}{t}\\
    &=\log(v/u)\|a\|_1\sum_k\|b_k\|_1<\infty.
  \end{aligned}
\]
This first establishes absolute convergence of the double series in
this norm, so the order of summation may be changed arbitrarily.
Summing first in $k$ gives $K_{j,a}*b$. Summing next in $j$, it follows
from
\[
  \sum_j K_{j,a}(z,t)
  =\frac{a(z/|z|)}{2\pi t|z|}\ind_{\{0<|z|<t\}}\qquad(z\ne 0)
\]
and the polar-coordinate formula in this section that the limit is precisely
$A_t^a b$. In particular, the norm of the remainder for the double truncation
$|j|,|k|\le N$ is controlled by the tail of the positive-term series outside
this square, and hence tends to zero.

For the second assertion, the $L^1$ estimate for the averaging operator gives
\[
  \|A_t^{a_n}f-A_t^a f\|_{L^1(\mathbb{R}^2\times[u,v],\,\dd x\,\dd t/t)}
  \le \log(v/u)\|a_n-a\|_1\|f\|_1 \longrightarrow 0.
\]
\end{proof}

\vspace{0.58em}
\noindent\textbf{Passing from local convergence to a distribution-function estimate.}\quad
This passage will be needed twice below. To avoid assuming convergence of
the full-time square norm, we spell out the procedure. Let $D\subset\mathbb{R}^2$
be a fixed measurable set, let $\lambda>0$, and suppose that, for every $n$,
\[
  |\{x\in D:\|F_n(x,\cdot)\|_{\mathcal{H}}>\lambda\}|\le M.
\]
Assume that $F_n\to F$ in the $L^1$ norm with respect to $\,\dd x\,\dd t/t$
on $\mathbb{R}^2\times[1/m,m]$ for every integer $m\ge 2$. Fix $m$, and
choose a subsequence $n_k$ for which the $L^1$ norm of the corresponding
difference is at most $2^{-k}$. By Tonelli's theorem, $\sum_k|F_{n_k}-F|$
is finite almost everywhere in this region. Fubini's theorem then shows
that, for almost every $x$, this subsequence converges for almost every $t$.
Consequently,
\[
  H_m(x):=
  \left(\int_{1/m}^m |F(x,t)|^2\frac{\,\dd t}{t}\right)^{1/2}
  \le \liminf_{k\to\infty}\|F_{n_k}(x,\cdot)\|_{\mathcal{H}}.
\]
If $H_m(x)>\lambda$, the sequence on the right must be strictly greater
than $\lambda$ from some term onward. Hence
\[
  \ind_{\{H_m>\lambda\}}
  \le \liminf_{k\to\infty}\ind_{\{\|F_{n_k}(x,\cdot)\|_{\mathcal{H}}>\lambda\}}.
\]
Integrating over $D$ and applying Fatou's lemma again gives
$|\{x\in D:H_m(x)>\lambda\}|\le M$. Since $H_m\uparrow\|F(x,\cdot)\|_{\mathcal{H}}$,
the upper level sets increase monotonically, and taking their union yields
\[
  |\{x\in D:\|F(x,\cdot)\|_{\mathcal{H}}>\lambda\}|\le M.
\]
The subsequence may depend on $m$, because the conclusion obtained each
time concerns only the same limit $F$.

\section{Proof of Theorem~\ref{thm:1.1}}\label{sec:3}
\subsection{Function Decomposition and the Good-Part Estimate}\label{subsec:3.1}

Fix $\lambda>0$ and $f\in L^1(\mathbb{R}^2)$. First take any finite subfamily
$\mathcal{I}$ from the decomposition in Lemma \ref{lem:2.1}, and set
\[
  \Omega'=\sum_{i\in\mathcal{I}}c_i a_i,\qquad
  A=\sum_{i\in\mathcal{I}}c_i.
\]
All angular sums below are restricted to $\mathcal{I}$, and the constants
sought must be independent of $\mathcal{I}$. For each $i$, set
$\lambda_i=\lambda/c_i$. This choice simultaneously gives
\[
  \sum_i\lambda_i^{-1}=A/\lambda,\qquad
  \sum_i c_i^2\lambda_i=\lambda A,\qquad
  c_i\lambda_i=\lambda.
\]
These three identities are used respectively for the exceptional set, the
square sum for the good part, and the cross terms for the bad part.

\step{1}{Selecting rectangles for each direction}
On the auxiliary plane, set $f_i(y)=f(B_i y)$, so that
$\|f_i\|_1=\delta_i^{-1}\|f\|_1$. Take all maximal dyadic squares $Q$
satisfying $|Q|^{-1}\int_Q |f_i|>\lambda_i$. They exist on the corresponding
level set, because along any chain of ancestors the averages are at most
$\|f_i\|_1/|Q|$, which tends to zero as the side length tends to infinity.
These maximal squares are pairwise disjoint. The area of a parent square
is four times that of its child, and hence
\[
  \lambda_i<\frac{1}{|Q|}\int_Q |f_i|
  \le \frac{4}{|\widehat Q|}\int_{\widehat Q}|f_i|\le 4\lambda_i.
\]
Outside their union, the differentiation theorem gives $|f_i|\le\lambda_i$
almost everywhere. Returning to the original coordinates, write $P=B_i Q$.
Since $|P|=\delta_i|Q|$,
\[
  \int_P |f|=\int_Q |f_i|,\qquad
  \sum_P |P|\le \lambda_i^{-1}\int |f_i|=\lambda_i^{-1}\|f\|_1,\qquad
  \sum_{i,P}|P|\le \lambda^{-1}A\|f\|_1.
\]
The last step uses only the disjointness of the rectangles for the same $i$.

\step{2}{The good and bad functions}
Write $f_P=|P|^{-1}\int_P f$. Define
\[
  b_{i,P}=(f-f_P)\ind_P,\qquad
  g_i=f\ind_{(\bigcup_P P)^c}+\sum_P f_P\ind_P.
\]
Then $\int b_{i,P}=0$, and
\[
  \|b_{i,P}\|_1\le \int_P |f|+|P||f_P|
  \le 2\int_P |f|\le 8\lambda_i |P|.
\]
Summing over $P$ gives $\sum_P\|b_{i,P}\|_1\le 2\|f\|_1$, so
$f=g_i+b_i$ holds in $L^1$, where $b_i=\sum_P b_{i,P}$. On the other hand,
\[
  \|g_i\|_1\le\|f\|_1,\qquad
  \|g_i\|_\infty\le 4\lambda_i,\qquad
  \|g_i\|_2^2\le \|g_i\|_\infty\|g_i\|_1\le 4\lambda_i\|f\|_1.
\]
Grouping by the side lengths of the original squares, set
$b_{i,k}=\sum_{\ell(Q)=2^k}b_{i,B_i Q}$. Then
$\sum_k\|b_{i,k}\|_1\le 2\|f\|_1$. Let $32Q$ be the square with the same
center and $32$ times the side length, and set
\[
  E=\bigcup_{i,Q}B_i(32Q),\qquad
  |E|\le 1024\sum_{i,P}|P|\le 1024 A\|f\|_1/\lambda.
\]
This set works simultaneously for all truncation parameters below.
Write $G=\sum_i c_i T_{a_i}g_i$. Substituting $h_i=c_i g_i$ into
Lemma~\ref{lem:2.2} gives
\begin{equation}\label{eq:3.1}
  \|G\|_{L_x^2(\mathcal{H})}^2
  =\left\|\sum_i c_i T_{a_i}g_i\right\|_{L_x^2(\mathcal{H})}^2
  \lesssim \sum_i c_i^2\lambda_i\|f\|_1=\lambda A\|f\|_1.
\end{equation}

\subsection{Bad-Part Estimate and Angular Summation}\label{subsec:3.2}

\step{1}{Supports and finite truncation}
For $i\ne 0$ and $p\in I_i$, with the arc center as the coordinate origin,
\[
  |B_i^{-1}p|^2=\cos^2(2\pi u)+\delta_i^{-2}\sin^2(2\pi u)
  \le 1+4\pi^2\qquad (|u|\le\delta_i).
\]
When $i=0$, the left-hand side is $1$. Thus $z\in\supp K_{j,i}$ implies
$|B_i^{-1}z|\le 2^{j+1}\sqrt{1+4\pi^2}<13\cdot 2^j$.
If $P=B_i Q$, $\ell(Q)=2^k$, and $k\ge j$, then
\[
  B_i^{-1}\bigl(\supp(K_{j,i}*b_{i,P})\bigr)
  \subset Q+B(0,13\cdot 2^j)\subset 32Q.
\]
The last inclusion follows from $2^{k-1}+13\cdot 2^j<16\cdot 2^k$.
All support inclusions are understood up to sets of measure zero.
The inclusion remains valid when summing over countably many $P$ at the
same scale, because $\sum_P\|b_{i,P}\|_1<\infty$ and $K_{j,i}\in L_x^1(\mathcal{H})$.

Set
\[
  F_N=G+\sum_i c_i\sum_{|j|,|k|\le N}K_{j,i}*b_{i,k}.
\]
On $E^c$, only the bad terms with $k<j$ remain. Let $s=j-k$, and write
$J_{N,s}=\{j\in\mathbb{Z}:|j|\le N,\ |j-s|\le N\}$. Here $1\le s\le 2N$.
Below, write $\rho=2^{-s}$ and $\varepsilon_s=2^{-s/12}$. Define on the
whole plane
\[
\begin{aligned}
  S_{N,s}&=\sum_{j\in J_{N,s}}\sum_i c_i K_{j,i}^{\varepsilon_s}*b_{i,j-s},\\
  R_{N,s}&=\sum_{j\in J_{N,s}}\sum_i c_i(K_{j,i}-K_{j,i}^{\varepsilon_s})*b_{i,j-s}.
\end{aligned}
\]
Set $S_N=\sum_s S_{N,s}$ and $R_N=\sum_s R_{N,s}$. Then
$F_N=G+S_N+R_N$ on $E^c$.

\step{2}{The mollification error}
For an $\mathcal{H}$-valued kernel $K$, taking the time norm first in
the convolution integral and then integrating in $x$ gives
$\|K*b\|_{L_x^1(\mathcal{H})}\le\|K\|_{L_x^1(\mathcal{H})}\|b\|_1$.
For fixed $s$, the map $j\mapsto j-s$ is injective, so
$\sum_{j\in J_{N,s}}\|b_{i,j-s}\|_1\le 2\|f\|_1$. By \eqref{eq:2.6},
$\|a_i\|_1\le 1$, and $\sqrt{\varepsilon_s}=2^{-s/24}$,
\begin{equation}\label{eq:3.2}
\begin{aligned}
  \|R_{N,s}\|_{L_x^1(\mathcal{H})}
  &\le\sum_{j,i}c_i\|(K_{j,i}-K_{j,i}^{\varepsilon_s})*b_{i,j-s}\|_{L_x^1(\mathcal{H})}\\
  &\lesssim 2^{-s/24}\sum_{j\in J_{N,s}}\sum_i c_i\|b_{i,j-s}\|_1
   \lesssim 2^{-s/24}A\|f\|_1.
\end{aligned}
\end{equation}
Thus $\|R_N\|_{L_x^1(\mathcal{H})}\lesssim A\|f\|_1$, with no need to
assume orthogonality of the errors for different $s$.

\step{3}{Summing the weights over the thin arcs}
The arclength-sum condition in \eqref{eq:2.3} gives
\begin{equation}\label{eq:3.3}
  \sup_l \sum_{i:\delta_i\le\delta_l}P_{il}\lesssim 1.
\end{equation}
Fix $l$. For $m\ge 0$, let $\mathcal{A}_m$ be the set of indices satisfying
$i\ne 0$, $\delta_i\le\delta_l$, and $d_{il}\le 2^m\delta_l$.
If $i\in\mathcal{A}_m$, the entire arc $I_i$ is contained in an arc centered at
$e_l$ or $-e_l$ with radius $(2^m+1)\delta_l$. If the normalized radius is at
least $1/2$, take the whole circle. Summing over these two arcs separately by
means of \eqref{eq:2.3} gives
\[
  \sum_{i\in\mathcal{A}_m}\delta_i\le C2^m\delta_l.
\]
Within $\mathcal{A}_0$, we have $P_{il}\le\delta_i/\delta_l$, so the
contribution is $O(1)$. For $m\ge 1$,
\[
  \sum_{i\in\mathcal{A}_m\setminus\mathcal{A}_{m-1}}P_{il}
  \le 2^{-2(m-1)}\delta_l^{-1}\sum_{i\in\mathcal{A}_m}\delta_i
  \lesssim 2^{-m}.
\]
Summing this in $m$, and separately accounting for the only possible case
$i=0$, namely $l=0$ with $P_{00}=1$, gives \eqref{eq:3.3}. Here all fine
scales within the same angular distance are summed at
once, so the number of fine scales does not appear.

\step{4}{Orthogonality of the time intervals and the cross terms}
Fix $N,s,h$; below, $j$ ranges over $J_{N,s}$. Set
\[
  V_{j,i}=(\ind_{J_{j,h}}K_{j,i}^{\varepsilon_s})*b_{i,j-s},\qquad
  S_{N,s,h}=\sum_{j,i}c_i V_{j,i}.
\]
The norm of each convolution in $L_x^2(\mathcal{H})$ is at most
$\|K_{j,i}^{\varepsilon_s}\|_{L_x^2(\mathcal{H})}\|b_{i,j-s}\|_1$,
so the square may be expanded. For fixed $h$, distinct $j\ne j'$ correspond
to pairwise disjoint time intervals, and their inner products are exactly
zero. Within each $j$, interchanging $i,l$ merely replaces the inner
product by its conjugate, and hence
\[
\begin{aligned}
  \|S_{N,s,h}\|_{L_x^2(\mathcal{H})}^2
  &=\sum_j\sum_{i,l}c_i c_l\langle V_{j,i},V_{j,l}\rangle_{L_x^2(\mathcal{H})}\\
  &\le 2\sum_{j,l}\sum_{i:\delta_i\le\delta_l}c_i c_l|\langle V_{j,i},V_{j,l}\rangle|.
\end{aligned}
\]
Terms of equal width are allowed to be counted twice in the upper bound.
For $\delta_i\le\delta_l$, each supporting rectangle of the first input
$b_{i,j-s}$ comes from a square of side length $2^{j-s}=2^j\rho$, and the
density bound may be taken as $\Lambda_i=8\lambda_i$. Substituting
$b'=b_{l,j-s}$ into Lemma~\ref{lem:2.4} gives
\[
  c_i c_l|\langle V_{j,i},V_{j,l}\rangle|
  \lesssim D_h 2^{-s/3}c_i\lambda_i c_l\|b_{l,j-s}\|_1P_{il}
  =D_h 2^{-s/3}\lambda c_l\|b_{l,j-s}\|_1P_{il}.
\]
The only factor on the right-hand side that depends on $P_i$ is $P_{il}$.
First sum in $i$ using \eqref{eq:3.3}, then sum in $j$ using
$\sum_j\|b_{l,j-s}\|_1\le 2\|f\|_1$, and finally use $\sum_l c_l=A$ to obtain
\begin{equation}\label{eq:3.4}
\begin{aligned}
  \|S_{N,s,h}\|_{L_x^2(\mathcal{H})}^2
  &\lesssim D_h 2^{-s/3}\lambda
  \sum_{j,l}\sum_{i:\delta_i\le\delta_l} c_l\|b_{l,j-s}\|_1P_{il}\\
  &\lesssim D_h 2^{-s/3}\lambda A\|f\|_1.
\end{aligned}
\end{equation}

\step{5}{Restoring the time variable and evaluating the distribution function}
For fixed $j$, the intervals $J_{j,h}$ partition the positive time axis,
and the terms with $h<-4$ vanish. Each mollified convolution for the
finitely many $j,i$ belongs to $L_x^2(\mathcal{H})$, and multiplication by
indicator functions that exhaust its time support gives convergence in this
norm. Thus $S_{N,s}=\sum_{h\ge -4}S_{N,s,h}$. Taking square roots in
\eqref{eq:3.4} and applying the triangle inequality gives
\[
  \|S_N\|_{L_x^2(\mathcal{H})}
  \lesssim (\lambda A\|f\|_1)^{1/2}
  \sum_{s=1}^{2N}2^{-s/6}\sum_{h=-4}^\infty 2^{-h_+}
  \lesssim (\lambda A\|f\|_1)^{1/2}.
\]
Here orthogonality among different $j$ is used only for fixed $s,h$.
The two remaining series each converge absolutely, so the final constant
is independent of $N$.

On $E^c$, if $\|F_N(x,\cdot)\|_{\mathcal{H}}>\lambda$, then the time norm
of at least one of $G,S_N,R_N$ exceeds $\lambda/3$. Using quadratic
estimates for the first two and a linear estimate for the last, together
with \eqref{eq:3.1} and \eqref{eq:3.2}, we obtain
\[
\begin{aligned}
  &|\{x\notin E:\|F_N(x,\cdot)\|_{\mathcal{H}}>\lambda\}|\\
  &\quad\le\frac{9}{\lambda^2}\|G\|_{L_x^2(\mathcal{H})}^2
  +\frac{9}{\lambda^2}\|S_N\|_{L_x^2(\mathcal{H})}^2
  +\frac{3}{\lambda}\|R_N\|_{L_x^1(\mathcal{H})}
  \lesssim A\|f\|_1/\lambda.
\end{aligned}
\]

\subsection{Passage to the Limit}\label{subsec:3.3}

\step{1}{Removing the spatial truncation}
Fix the finite family $\mathcal{I}$ and $\lambda$. For each $i$, we have
$g_i\in L^1\cap L^2$ and $\sum_k\|b_{i,k}\|_1\le 2\|f\|_1$.
By Lemma~\ref{lem:2.5}, on every compact time interval the original double
truncation satisfies
\[
  F_N\longrightarrow\sum_i c_i\left(A_t^{a_i}g_i+\sum_k A_t^{a_i}b_{i,k}\right)
  =\sum_i c_i A_t^{a_i}f=A_t^{\Omega'}f
  \quad\text{in }L^1(\,\dd x\,\dd t/t).
\]
Here the limit is taken for the unmollified $F_N$, so there is no need to
identify separately the limits of $S_N$ or $R_N$. The set $E$ is independent
of $N$. Taking $D=E^c$ in the argument at the end of Subsection~\ref{subsec:2.3},
and then adding $|E|$, gives
\[
  |\{x:\mu_{\Omega'}f(x)>\lambda\}|
  \le |E|+|\{x\notin E:\mu_{\Omega'}f(x)>\lambda\}|
  \lesssim A\|f\|_1/\lambda.
\]

\step{2}{Removing the angular truncation}
Exhaust the index set in Lemma~\ref{lem:2.1} by an increasing sequence of
finite families $\mathcal{I}_n$, and write
$\Omega_n=\sum_{i\in\mathcal{I}_n}c_i a_i$. Then
\[
  \|\Omega-\Omega_n\|_1\le\sum_{i\notin\mathcal{I}_n}c_i\longrightarrow 0,\qquad
  \sum_{i\in\mathcal{I}_n}c_i\le\sum_i c_i\lesssim\|\Omega\|_{H^1}.
\]
The exceptional set for each finite family has already been included in the
whole-plane estimate in the previous step. Thus, even though the exceptional
sets may vary with $n$, we may directly take $D=\mathbb{R}^2$. By the second
part of Lemma~\ref{lem:2.5}, $A_t^{\Omega_n}f$ converges to $A_t^\Omega f$
in the $L^1(\,\dd x\,\dd t/t)$ norm on every compact time interval. Applying
the limiting argument for distribution functions once more gives
\[
  \lambda|\{x:\mu_\Omega f(x)>\lambda\}|
  \lesssim \|\Omega\|_{H^1(S^1)}\|f\|_{L^1(\mathbb{R}^2)}.
\]
Letting $\lambda\to\infty$ shows that the square function is finite almost
everywhere. Taking the supremum over $\lambda>0$ yields \eqref{eq:1.1}.\hfill\qedsymbol

\section{Proof of Theorem~\ref*{thm:1.2}}\label{sec:4}
\subsection{Calder\'on--Zygmund Decomposition and Scale Splitting}\label{subsec:4.1}

Taking the supremum over all cubes $P\subset\mathbb{R}^2$ with sides parallel
to the coordinate axes, define
\[
  M_{\mathrm{HL}}f(x)=\sup_{P\ni x}\frac{1}{|P|}\int_P |f(y)|\,\dd y,\qquad
  O=\{x:M_{\mathrm{HL}}f(x)>\lambda\}.
\]
We use the standard Whitney decomposition of $O$; see Stein
\cite[Chapter I, Sections 2--3, and Chapter VI, Section 1]{ref10},
and Beltran, Roos, and Seeger
\cite[Section 4.4, (4.7), and the decomposition following it]{ref14}.

\begin{lemma}[Whitney-type Calder\'on--Zygmund decomposition]\label{lem:4.1}
There exists a family $\mathcal{Q}$ of pairwise disjoint half-open dyadic
cubes such that $O=\bigcup_{Q\in\mathcal{Q}}Q$ and
\[
  5\operatorname{diam}(Q)\le\operatorname{dist}(Q,O^c)
  \le 12\operatorname{diam}(Q)\qquad (Q\in\mathcal{Q}).
\]
\end{lemma}

Let $f_Q=|Q|^{-1}\int_Q f$. Then $f=g+b$, where
\[
  g=f\ind_{O^c}+\sum_Q f_Q\ind_Q,\qquad
  b=\sum_Q b_Q,\qquad
  b_Q=(f-f_Q)\ind_Q.
\]
Moreover,
\begin{equation}\label{eq:4.1}
\begin{gathered}
  \supp b_Q\subset\overline{Q},\qquad
  \int b_Q=0,\qquad
  \|b_Q\|_1\lesssim\lambda|Q|,\\
  \sum_Q |Q|=|O|\lesssim\frac{\|f\|_1}{\lambda},\qquad
  \sum_Q\|b_Q\|_1\le 2\|f\|_1,\qquad
  \|g\|_1\le\|f\|_1,\qquad
  \|g\|_\infty\lesssim\lambda,\\
  \sup_{Q\in\mathcal Q}\#\{Q'\in\mathcal Q:2Q'\cap 2Q\ne\varnothing\}\lesssim 1.
\end{gathered}
\end{equation}

By Chebyshev's inequality, the strong-type estimate of Al-Salman et al.
\cite{ref7} at $p=2$, and \eqref{eq:4.1},
\[
  \left|\left\{x:\mu_\Omega g(x)>
  \frac{\lambda}{2}\bigl(1+\|\Omega\|_{L(\log^+ L)^{1/2}}\bigr)\right\}\right|
  \lesssim\frac{\|g\|_\infty\|g\|_1}{\lambda^2}
  \lesssim\frac{\|f\|_1}{\lambda}.
\]

For the bad part, let $R_0=2^{10}$ and $E=\bigcup_{Q\in\mathcal Q}(64R_0)Q$.
Since $|E|\le(64R_0)^2\sum_Q|Q|\lesssim\|f\|_1/\lambda$, it suffices to
estimate its contribution on $E^c$. Write $x'=x/|x|$, let
$h(r)=r\ind_{(1,2]}(r)$, and set
\[
  \psi(x)=|x|^{-n}h(|x|)\Omega(x'),\qquad
  \psi_t(x)=t^{-n}\psi(t^{-1}x)
  =\frac{\Omega(x')}{t|x|}\ind_{(t,2t]}(|x|).
\]
Since $(0,t]=\bigsqcup_{k<0}(2^kt,2^{k+1}t]$,
\[
  \frac{\Omega(x')}{t|x|}\ind_{(0,t]}(|x|)
  =\sum_{k<0}\frac{2^k\Omega(x')}{2^kt|x|}\ind_{(2^kt,2^{k+1}t]}(|x|)
  =\sum_{k<0}2^k\psi_{2^kt}(x).
\]
As in \cite[(1.2)]{ref3}, Minkowski's inequality and the substitution $u=2^kt$ give
\[
  \mu_\Omega b(x)\le\sum_{k<0}2^k\|\psi_{2^kt}*b(x)\|_{\mathcal H}
  =\|\psi_t*b(x)\|_{\mathcal H}=:g_\psi(b)(x).
\]
By subadditivity and the estimates for $g$ and $E$, it remains only to prove that
\begin{equation}\label{eq:4.2}
  \left|\left\{x\notin E:g_\psi(b)(x)>
  \frac{\lambda}{2}\bigl(1+\|\Omega\|_{L(\log^+ L)^{1/2}}\bigr)\right\}\right|
  \lesssim\frac{\|f\|_1}{\lambda}.
\end{equation}

Set
\[
\begin{aligned}
  \psi_t(x)&=\sum_{j\in\mathbb Z}|x|^{-n}h(t^{-1}|x|)\Omega(x')\ind_{(1,2]}(2^{-j}t)\\
  &:=\sum_{j\in\mathbb Z}L_j(x,t),\\
  B_m&:=\sum_{\ell(Q)=2^m}b_Q.
\end{aligned}
\]
Write $[L_j]_t(x)=L_j(x,t)$, and use the same convention for other kernels
depending on $t$. By \eqref{eq:4.1},
\[
  \sum_m\|B_m\|_1=\sum_Q\|b_Q\|_1\le 2\|f\|_1.
\]
If $2^j<t\le 2^{j+1}$, $\ell(Q)=2^{j-s}$, and $s<10$, then
$2^j<R_0\ell(Q)$. For $x\notin E$ and $y\in Q$,
\[
  |x-y|\ge(32R_0-\tfrac12)\ell(Q)>4R_0\ell(Q)>2t,
\]
and therefore $[L_j]_t*b_Q(x)=0$. Hence
\[
  \psi_t*b(x)=\sum_{s\ge 10}\sum_{j\in\mathbb Z}[L_j]_t*B_{j-s}(x),
  \qquad x\notin E.
\]

We decompose $S^1$ according to the size of $|\Omega|$. For $i\ge 0$, let
$s_i=2^{i+6}$, and set
\[
\begin{aligned}
  E_i&=\{\theta\in S^1:2^i\le\log_2(2+|\Omega(\theta)|)<2^{i+1}\},\\
  m_i&=\max\left\{
    \frac{2\int_{E_i}|\Omega(\theta)|\,\dd\sigma(\theta)}
         {1+\|\Omega\|_{L(\log^+ L)^{1/2}}},\;2^{-i}
  \right\},\qquad
  \Omega_i=\frac{\Omega\ind_{E_i}}
    {m_i\bigl(1+\|\Omega\|_{L(\log^+ L)^{1/2}}\bigr)}.
\end{aligned}
\]
Thus $\Omega=\bigl(1+\|\Omega\|_{L(\log^+ L)^{1/2}}\bigr)\sum_i m_i\Omega_i$.
Since $\log(2+|\Omega|)\ge 2^i\log 2$ on $E_i$, we obtain
\[
  \|\Omega_i\|_1\le\frac12,\qquad
  \|\Omega_i\|_\infty\le 2^{i+2^{i+1}}\le 2^{s_i/16},\qquad
  \sum_i s_i^{-1}=\frac{1}{32},
\]
and
\begin{equation}\label{eq:4.3}
\begin{aligned}
  \sum_i m_i\sqrt{s_i}
  &\le 8\sum_i 2^{-i/2}+\frac{16}{1+\|\Omega\|_{L(\log^+ L)^{1/2}}}
     \sum_i 2^{i/2}\int_{E_i}|\Omega(\theta)|\,\dd\sigma(\theta)\\
  &\lesssim 1+\frac{\|\Omega\|_{L(\log^+ L)^{1/2}}}
    {1+\|\Omega\|_{L(\log^+ L)^{1/2}}}\lesssim 1.
\end{aligned}
\end{equation}

At the $i$th level, if $s>s_i$, then $\|\Omega_i\|_\infty\le 2^{s_i/16}<2^{s/16}$,
so truncation at height $2^{s/16}$ does not change $\Omega_i$.
For $10\le s\le s_i$, each bad cube occurs at $s_i-9$ dyadic scales, whereas
\eqref{eq:4.3} gives only the weight $\sqrt{s_i}$. Substituting $\Omega_i$
level by level into $L_j$, we obtain on $E^c$
\[
\begin{aligned}
  &\frac{\psi_t*b(x)}{1+\|\Omega\|_{L(\log^+ L)^{1/2}}}\\
  &\quad=\sum_{i\ge 0}m_i\left.\left(
    \sum_{s>s_i}\sum_j[L_j]_t*B_{j-s}(x)
    \right)\right|_{\Omega=\Omega_i}+V(x,t),\\
  &V(x,t)=\sum_{i\ge 0}m_i\left.\left(
    \sum_{s=10}^{s_i}\sum_j[L_j]_t*B_{j-s}(x)
    \right)\right|_{\Omega=\Omega_i}.
\end{aligned}
\]
Here $V$ denotes the signed sum over the intermediate scales. For each
fixed $t$, only one $j$ contributes. Since
\[
  \sum_i m_i\|\Omega_i\|_1\sum_m\|B_m\|_1<\infty,
\]
the above rearrangement is justified in $L^1(\mathbb R^2)$.

\subsection{Small Scales}\label{subsec:4.2}

Let $\beta=1/16$, and fix $i$ and $s>s_i$. Throughout this subsection,
let $\Omega=\Omega_i$, and set
\[
  \Omega_s(\theta)=
  \begin{cases}
    \Omega(\theta),&|\Omega(\theta)|>2^{\beta s},\\
    0,&|\Omega(\theta)|\le 2^{\beta s},
  \end{cases}
  \qquad \widetilde\Omega_s=\Omega-\Omega_s.
\]
Choose a nonnegative function $\zeta\in C_c^\infty(\mathbb R)$ such that
$\supp\zeta\subset\{|r|<2^{-10}\}$ and $\int\zeta=1$. Let $k(r):=r^{-n}h(r)$,
extended by zero for $r\le 0$. Here $k_t(r)=t^{-1}k(t^{-1}r)$ and
$\zeta_t(r)=t^{-1}\zeta(t^{-1}r)$.
Since $t^{1-n}k_t(r)=r^{-n}h(t^{-1}r)$, decompose $L_j(x,t)$ as
\[
  L_j(x,t)=K_j^{(s)}(x,t)+R_j^{(s)}(x,t)+S_j^{(s)}(x,t),
\]
where, for $x=r\theta$,
\[
\begin{aligned}
  S_j^{(s)}(r\theta,t)&=\ind_{(1,2]}(2^{-j}t)\Omega(\theta)t^{1-n}
    \bigl[k_t(r)-(k_t*\zeta_{t2^{-\beta s}})(r)\bigr],\\
  R_j^{(s)}(r\theta,t)&=\ind_{(1,2]}(2^{-j}t)\Omega_s(\theta)t^{1-n}
    (k_t*\zeta_{t2^{-\beta s}})(r),\\
  K_j^{(s)}(r\theta,t)&=\ind_{(1,2]}(2^{-j}t)\widetilde\Omega_s(\theta)t^{1-n}
    (k_t*\zeta_{t2^{-\beta s}})(r).
\end{aligned}
\]
By \eqref{eq:4.3}, $\|\Omega\|_\infty\le 2^{s_i/16}<2^{\beta s}$. Therefore,
\[
  \Omega_s=0,\qquad R_j^{(s)}=0,\qquad L_j=K_j^{(s)}+S_j^{(s)}.
\]

Let $v(r)=r^n(k*\zeta_{2^{-\beta s}})(r)$. By scaling and Young's inequality,
\[
\begin{gathered}
  t^{1-n}(k_t*\zeta_{t2^{-\beta s}})(r)
    =t^{-n}(k*\zeta_{2^{-\beta s}})(t^{-1}r)
    =r^{-n}v(t^{-1}r),\qquad \supp v\subset[1/2,4],\\
  \left\|\left(\frac{\dd}{\dd r}\right)^\ell v\right\|_2
    \le c_\ell\sum_{m=0}^\ell\|k\|_2\|\zeta_{2^{-\beta s}}^{(m)}\|_1
    \le c_\ell 2^{\beta s\ell}\|h\|_2.
\end{gathered}
\]
Thus, in \cite[p. 269]{ref3}, we may take $K_j=K_j^{(s)}$, replace $\Omega$
by $\widetilde\Omega_s$, and take $C(\ell)=c_\ell 2^{\beta s\ell}\|h\|_2$.
Following the localized decomposition in that paper (see also Seeger
\cite{ref16}), choose a partition $\{S_\nu^s\}_{\nu=1}^{N_0}$ of $S^{n-1}$
and points $e_\nu^s\in S_\nu^s$ such that
\[
  \operatorname{diam}(S_\nu^s)\le 2^{-s-10},\qquad
  N_0\asymp 2^{(n-1)s},\qquad
  |e_\nu^s-e_{\nu'}^s|\ge c2^{-s}\quad(\nu\ne\nu').
\]
Choose $\varphi\in C_0^\infty(\mathbb R)$ supported in $[-2,2]$ and
equal to $1$ on $[-1,1]$. For $0<\delta<1$, define
\[
\begin{aligned}
  \varphi_\nu^{(s)}(\xi)
    &=\varphi\Bigl(2^{\delta s}\langle\xi,e_\nu^s\rangle/|\xi|\Bigr)\,
      \qquad (\xi\ne 0),\\
  K_j^{(s,\nu)}(x,t)&=K_j^{(s)}(x,t)\ind_{S_\nu^s}(x'),\\
  M_j^{(s)}(x,t)&=\sum_\nu\mathcal F^{-1}(\varphi_\nu^{(s)})*[K_j^{(s,\nu)}]_t(x),\\
  \mathcal F([M_j^{(s)}]_t)(\xi)
    &=\sum_\nu\varphi_\nu^{(s)}(\xi)\mathcal F([K_j^{(s,\nu)}]_t)(\xi).
\end{aligned}
\]
Here $\mathcal F$ denotes the Fourier transform in $x$.

We apply \cite[Lemmas 3 and 4]{ref3} to $b_Q$ in the roles of $f_Q$ and
$g_Q$, respectively. By \eqref{eq:4.1}, the height in the first lemma may
be taken as $C\lambda$, while the second lemma uses $\int g_Q=0$. Choose
a smooth function $\gamma$ supported in $1/2\le|\xi|\le 2$ such that
$\sum_{j\in\mathbb Z}\gamma(2^j\xi)^2=1$ for $\xi\ne 0$, and let
$\widehat\Gamma_k(\xi)=\gamma(2^{-k}\xi)$. Since
$\|\Gamma_k\|_1=\|\Gamma_0\|_1$ and $\|\nabla\Gamma_k\|_1=2^k\|\nabla\Gamma_0\|_1$,
for $\ell(Q)=2^{j-s}$ and any $y'\in Q$,
\[
\begin{aligned}
  \Gamma_k*g_Q(x)&=\int_Q[\Gamma_k(x-y)-\Gamma_k(x-y')]g_Q(y)\,\dd y,\\
  \|\Gamma_k*g_Q\|_1
    &\le\min\{2\|\Gamma_k\|_1,\operatorname{diam}(Q)\|\nabla\Gamma_k\|_1\}\|g_Q\|_1
    \lesssim\min\{1,2^{k+j-s}\}\|g_Q\|_1.
\end{aligned}
\]

\begin{lemma}[{Estimates of Fan and Sato \cite[Lemmas 3 and 4, (4.12), (4.13), and (4.17)]{ref3}}]\label{lem:4.2}
Let
$N\ge n+1$ be an integer, and let $0<\varepsilon<1$. Then
\begin{equation}\label{eq:4.4}
  \left\|\sum_j[M_j^{(s)}]_t*B_{j-s}\right\|_{L^2(\mathcal H)}^2
  \le c\|h\|_2^2\,2^{2s\beta}2^{-\delta s}\lambda\sum_Q\|b_Q\|_1,
\end{equation}
\begin{equation}\label{eq:4.5}
\begin{aligned}
  \left\|\sum_j[K_j^{(s)}-M_j^{(s)}]_t*B_{j-s}\right\|_{L^1(\mathcal H)}
  &\le c_N\|h\|_2\bigl(2^{-\varepsilon s}
       +2^{\beta sN}2^{(n+(\varepsilon+\delta-1)N)s}\bigr)
       2^{\beta s}\sum_Q\|b_Q\|_1,\\
  \left\|\sum_j[S_j^{(s)}]_t*B_{j-s}\right\|_{L^1(\mathcal H)}
  &\le c\|\Omega\|_1\bigl(\omega(2^{-\beta s-9})+2^{-\beta s}\|h\|_2\bigr)
       \sum_Q\|b_Q\|_1.
\end{aligned}
\end{equation}
Here
\[
  \omega(t)=\sup_{|u|<t/2}
  \left(\int_0^\infty|h(r-u)-h(r)|^2\,\dd r\right)^{1/2}.
\]
\end{lemma}

We now sum over the levels. In the following estimates,
$|_{\Omega=\Omega_i}$ indicates that the kernel $\Omega_i$
is used in the preceding construction.

\begin{lemma}\label{lem:4.3}
Let $\delta=1/2$, $\varepsilon=1/4$, and $N=12$. Then
\[
\begin{aligned}
  \left\|\sum_i m_i\left.\left(
    \sum_{s>s_i}\sum_j[M_j^{(s)}]_t*B_{j-s}
    \right)\right|_{\Omega=\Omega_i}\right\|_{L^2(\mathcal H)}
  &\lesssim(\lambda\|f\|_1)^{1/2},\\
  \left\|\sum_i m_i\left.\left(
    \sum_{s>s_i}\sum_j[L_j-M_j^{(s)}]_t*B_{j-s}
    \right)\right|_{\Omega=\Omega_i}\right\|_{L^1(\mathcal H)}
  &\lesssim\|f\|_1.
\end{aligned}
\]
\end{lemma}

\begin{proof}
For $n=2$ and $\beta=1/16$,
\[
  \tfrac12(2\beta-\delta)=\beta-\varepsilon
  =n+(\varepsilon+\delta-1)N+\beta(N+1)=-\tfrac{3}{16}.
\]
Recall that $h(r)=r\ind_{(1,2]}(r)$. If $|u|<t/2$ and $0<t<1$, the symmetric
difference of the two intervals before and after translation has length $2|u|$,
while the difference of the function values on their intersection is $u$.
Therefore,
\[
  \int_0^\infty|h(r-u)-h(r)|^2\,\dd r\le 8|u|+u^2\lesssim t,\qquad
  \omega(2^{-\beta s-9})+2^{-\beta s}\|h\|_2\lesssim 2^{-s/32}.
\]
For each $i$ and $s>s_i$, we have $L_j-M_j^{(s)}=K_j^{(s)}-M_j^{(s)}+S_j^{(s)}$.
Applying Minkowski's inequality separately to the two terms and using
\eqref{eq:4.1}, \eqref{eq:4.4}, and \eqref{eq:4.5} gives the respective bounds
\[
\begin{aligned}
  C(\lambda\|f\|_1)^{1/2}\sum_i m_i\sum_{s>s_i}2^{-3s/16}
    &\lesssim(\lambda\|f\|_1)^{1/2},\\
  C\|f\|_1\sum_i m_i\sum_{s>s_i}(2^{-3s/16}+2^{-s/32})
    &\lesssim\|f\|_1.
\end{aligned}
\]
The last step uses, for $\kappa>0$,
$\sum_{s>s_i}2^{-\kappa s}=2^{-\kappa(s_i+1)}/(1-2^{-\kappa})$, and,
from \eqref{eq:4.3}, $\sum_i m_i\le\sum_i m_i\sqrt{s_i}\lesssim 1$.
\end{proof}

\subsection{Intermediate Scales and Completion of the Proof}\label{subsec:4.3}

For $t\in I_j=[2^j,2^{j+1})$, write $r=2^j$, and set
\[
  \mathcal Q_{i,r}=\{Q\in\mathcal Q:2^{-s_i}r\le\ell(Q)\le r/R_0\},
  \qquad \,\dd\mu_Q(y)=|b_Q(y)|\,\dd y.
\]
For $\ell(Q)=2^{j-s}$, the condition $Q\in\mathcal Q_{i,r}$ is equivalent to
$10\le s\le s_i$. The half-open intervals in the definitions of $L_j$ and $h$
may be changed to $[1,2)$, because the endpoints do not affect the
convolutions for almost every $t$.

Divide $S^1$ into four half-open arcs $\Gamma$ of length $\pi/2$, centered on
the coordinate axes. For each $\Gamma$, rotate the coordinates by an integer
multiple of $\pi/2$ so that the positive horizontal semiaxis bisects $\Gamma$.
In these coordinates, define
\[
  \gamma_i(\tau)=\left|\Omega_i\!\left(\frac{(1,\tau)}{\sqrt{1+\tau^2}}\right)\right|
    \ind_{[-1,1)}(\tau).
\]
Since $d\sigma=d\tau/(1+\tau^2)$, it follows from \eqref{eq:4.3} that
$\|\gamma_i\|_1\le 2\|\Omega_i\|_1\le 1$ and
$\|\gamma_i\|_\infty\le 2^{s_i/16}$.

For $\eta$ supported in $[-1,1]$ and $z=(u,v)$ with $u>0$, define
\[
  K_t^\eta(z)=\frac{\eta(v/u)}{t|z|}\ind_{[t,2t)}(|z|),\qquad
  \Phi_r^\eta(z)=r^{-2}\varphi_0(u/r)\eta(v/u).
\]
Here $\varphi_0\in C_c^\infty((1/8,8))$ is nonnegative and equals $1$ on
$[1/4,5]$. When $u\le 0$, both kernels are defined to be zero. Taking
absolute values in the sum defining $V$ gives
\[
  |V(x,t)|\le\sum_\Gamma V_\Gamma(x,t),\qquad
  V_\Gamma(x,t)=\sum_{i\ge 0}m_i\sum_{Q\in\mathcal Q_{i,r}}K_t^{\gamma_i}*\mu_Q(x).
\]

Fix $\Gamma$. We use three lemmas of Chen, Ji, and Wang
\cite[Lemmas 3.3--3.5]{ref15}, stated here in our notation. The required bounds
follow from \eqref{eq:4.1}, \eqref{eq:4.3}, and the above estimates for $\gamma_i$.

\begin{lemma}\label{lem:4.4}
For each $i,Q$, a measurable set $Z_{i,Q}$ can be chosen; for every dyadic $r$
satisfying $Q\in\mathcal Q_{i,r}$, functions $T_{i,r,Q}\ge 0$ and weights
$0\le\gamma_{i,r,Q,y}(\tau)\le\gamma_i(\tau)$, jointly measurable in $(y,\tau)$,
can be chosen so that, for $x\notin Z_{i,Q}$ and $r\le t<2r$,
\[
  K_t^{\gamma_i}*\mu_Q(x)\le\int_Q K_t^{\gamma_{i,r,Q,y}}(x-y)\,\dd\mu_Q(y)
    +T_{i,r,Q}(x).
\]
Let $Z=\bigcup_{i,Q}Z_{i,Q}$, and, for $t\in I_j$ and $r=2^j$, set
\[
  T(x,t)=\sum_i m_i\sum_{Q\in\mathcal Q_{i,r}}T_{i,r,Q}(x),\qquad
  U_{i,r,Q}(x)=\int_Q\Phi_r^{\gamma_{i,r,Q,y}}(x-y)\,\dd\mu_Q(y).
\]
The above choices can be made so that
\[
  |Z|\lesssim\frac{\|f\|_1}{\lambda},\qquad
  \|T\|_{L^1(\mathcal H)}\lesssim\|f\|_1,\qquad
  \sum_r\sum_{Q\in\mathcal Q_{i,r}}\|U_{i,r,Q}\|_2^2
    \lesssim\lambda\|f\|_1\quad(i\ge 0).
\]
\end{lemma}

Let $a_i=2^{-6s_i}$, and let $P_a$ denote averaging over dyadic intervals of
length $a$. For the weights in Lemma~\ref{lem:4.4}, write
\[
  \alpha_{i,r,Q,y}=(I-P_{a_i})\gamma_{i,r,Q,y}.
\]

\begin{lemma}\label{lem:4.5}
For $t\in I_j$ and $r=2^j$, set
\[
  D_i(x,t)=\sum_{Q\in\mathcal Q_{i,r}}
    \int_Q K_t^{\alpha_{i,r,Q,y}}(x-y)\,\dd\mu_Q(y).
\]
Then
\[
  \|D_i\|_{L^2(\mathcal H)}^2\lesssim\lambda\|f\|_1,\qquad
  \left\|\sum_i m_iD_i\right\|_{L^2(\mathcal H)}
    \lesssim(\lambda\|f\|_1)^{1/2}.
\]
\end{lemma}

\begin{lemma}\label{lem:4.6}
There exist nonnegative functions $\mathcal B_j$ such that, for $t\in I_j$ and $r=2^j$,
\[
  0\le\sum_i m_i\sum_{Q\in\mathcal Q_{i,r}}
    \int_Q K_t^{P_{a_i}\gamma_{i,r,Q,y}}(x-y)\,\dd\mu_Q(y)
    \le\mathcal B_j(x),
\]
and
\[
  \left\|\left(\sum_j\mathcal B_j^2\right)^{1/2}\right\|_{1,\infty}\lesssim\|f\|_1.
\]
\end{lemma}

\begin{proof}[Proof of Theorem~\ref*{thm:1.2}]
For $x\notin Z$ and $t\in I_j$, apply Lemma~\ref{lem:4.4} and write
$\gamma_{i,r,Q,y}=\alpha_{i,r,Q,y}+P_{a_i}\gamma_{i,r,Q,y}$.
The first term gives the sum in Lemma~\ref{lem:4.5}, while the second is
controlled by Lemma \ref{lem:4.6}. Therefore,
\[
  V_\Gamma(x,t)\le T(x,t)+\left|\sum_i m_iD_i(x,t)\right|+\mathcal B_j(x).
\]
For fixed $t$, since $\|K_t^\eta\|_1\le\|\eta\|_1$,
$\|P_{a_i}\gamma_i\|_1=\|\gamma_i\|_1\le 1$, and by \eqref{eq:4.1} and
\eqref{eq:4.3}, these sums of integrals converge absolutely in $L_x^1$.
Since $\int_{I_j}\,\dd t/t=\log 2$,
\[
  \left\|\sum_j\ind_{I_j}(t)\mathcal B_j(x)\right\|_{\mathcal H}
    =\sqrt{\log 2}\left(\sum_j\mathcal B_j(x)^2\right)^{1/2}.
\]
Taking $\mathcal H$ norms and applying the three lemmas above and
Chebyshev's inequality, we obtain, for every $c>0$,
\[
  |\{x:\|V_\Gamma(x,\cdot)\|_{\mathcal H}>c\lambda\}|
    \lesssim_c |Z|+\frac{\|f\|_1}{\lambda}+\frac{\lambda\|f\|_1}{\lambda^2}
    \lesssim_c\frac{\|f\|_1}{\lambda}.
\]
Applying this estimate with $c/4$ on each of the four arcs gives
\begin{equation}\label{eq:4.6}
  |\{x\notin E:\|V(x,\cdot)\|_{\mathcal H}>c\lambda\}|
    \lesssim_c\frac{\|f\|_1}{\lambda}.
\end{equation}

On $E^c$, the sum of the two terms in Lemma~\ref{lem:4.3} equals
\[
  \frac{(\psi_t*b)(x)}{1+\|\Omega\|_{L(\log^+ L)^{1/2}}}-V(x,t).
\]
Thus, by the triangle inequality in $\mathcal H$, Lemma~\ref{lem:4.3}, and
\eqref{eq:4.6} with $c=1/6$,
\[
  \left|\left\{x\notin E:
    \frac{g_\psi(b)(x)}{1+\|\Omega\|_{L(\log^+ L)^{1/2}}}>\frac{\lambda}{2}
  \right\}\right|\lesssim
  \frac{\lambda\|f\|_1}{\lambda^2}+\frac{\|f\|_1}{\lambda}
  \lesssim\frac{\|f\|_1}{\lambda}.
\]
This proves \eqref{eq:4.2}. Combining this with the decomposition at the beginning of
this section and taking the supremum over $\lambda>0$ yields the weak-type
estimate asserted in Theorem~\ref{thm:1.2}.

For $\Omega\ne 0$, applying this estimate to $\Omega/\|\Omega\|_1$ also gives
\[
  \|\mu_\Omega f\|_{1,\infty}
  \lesssim \|\Omega\|_1
  \left\|\frac{\Omega}{\|\Omega\|_1}\right\|_{L(\log^+ L)^{1/2}}
  \|f\|_1,
\]
because $\|\Omega/\|\Omega\|_1\|_{L(\log^+ L)^{1/2}}\ge\sqrt{\log 2}$.
\end{proof}

\section{Discussion of the Function Spaces of Angular Kernels}\label{sec:5}

\subsection{A Hardy-Space Kernel Not Belonging to Any Logarithmic Integrability Class with Positive Exponent}\label{subsec:5.1}

We continue to use normalized circular coordinates. For $j\ge 3$, take an arc
$I_j$ with left endpoint $2^{-j}$ and length
$\delta_j=\exp\!\left(-2^{j^2}\right)$. Let $a_j$ take the values
$1/\sigma(I_j)$ and $-1/\sigma(I_j)$ on the first and second halves of
this arc, respectively, and vanish outside $I_j$. Write $a_j^*(p)=a_j(-p)$,
and set
\begin{equation}\label{eq:5.1}
  F=\sum_{j\ge 3}2^{-j}(a_j+a_j^*).
\end{equation}

\point{1}{Disjoint supports and atomic normalization}
Here $\delta_j$ denotes specifically the full length of the arc in this
example. For $j\ge 3$, we have $2^{j^2}>(j+2)\log 2$, and hence
$\delta_j<2^{-j-2}$. Thus $2^{-(j+1)}+\delta_{j+1}<2^{-j}$, so adjacent
supporting arcs are disjoint, and all the arcs lie in $(0,1/4)$. The
antipodal arcs lie in $(1/2,3/4)$ and are also pairwise disjoint. Since
the two half-arcs have equal measure,
\[
  \int a_j\,\dd\sigma=0,\qquad
  \|a_j\|_\infty=\frac{1}{\sigma(I_j)},\qquad
  \|a_j\|_1=1.
\]
The antipodal map preserves measure, so $a_j^*$ has the same properties.
The series \eqref{eq:5.1} converges absolutely in $L^1$, and
$\|F\|_{H^1}\le 2\sum_{j\ge 3}2^{-j}=1/2$. Termwise integration and the
antipodal map give $\int F=0$ and $F(-p)=F(p)$.

\point{2}{Divergence for every positive logarithmic exponent}
On $I_j$, all terms except $2^{-j}a_j$ vanish, so $|F|=2^{-j}/\sigma(I_j)$.
Fix $\alpha>0$ and $c>0$, and set
\[
  A_j=\frac{2^{-j}}{c\sigma(I_j)}
     =\frac{2^{-j}\exp\!\left(2^{j^2}\right)}{c}.
\]
Then $A_j\to\infty$, and
\[
  \log(e+A_j)=2^{j^2}-j\log 2-\log c+\log(1+e/A_j)\sim 2^{j^2}.
\]
Therefore,
\[
  \int_{I_j}\Phi_\alpha(|F|/c)\,\dd\sigma
  =\frac{2^{-j}}{c}\log^\alpha(e+A_j)
  \sim\frac{1}{c}\,2^{\alpha j^2-j}\longrightarrow\infty.
\]
Here we use $\alpha j^2-j\to\infty$. The antipodal arcs make the same
contribution, so disjointness of the supports gives
$\int\Phi_\alpha(|F|/c)\,\dd\sigma=\infty$ for every $c>0$. This proves the
first part of \eqref{eq:1.3} and shows that $\mathcal Z_1\subsetneq H^1$.
At the same time, by the absolute-value criterion stated in
Section~\ref{sec:1}, $|F|\notin H^1$, and, after subtracting the constant
$\int F\,\dd\sigma$, it still does not belong to $H^1$.

\subsection{Subtracting the Mean from a Nonnegative Density and the Reverse Non-Inclusions}\label{subsec:5.2}

Let $s_0=\exp(-e^2)$, $\beta>1$, and $\gamma\ge 0$, and set
\begin{equation}\label{eq:5.2}
  h_{\beta,\gamma}(u)
  =\frac{1}{u[\log(1/u)]^\beta[\log\log(1/u)]^\gamma}
  \qquad (0<u<s_0).
\end{equation}
Set this function equal to zero on the remainder of $[0,1/2)$, and then
extend it periodically with period $1/2$. Write
\[
  B_{\beta,\gamma}(\vartheta(u))
  =h_{\beta,\gamma}(u)-2\int_0^{1/2}h_{\beta,\gamma}(v)\,\dd v.
\]

\point{1}{Change of variables and logarithmic equivalence}
By periodicity with period $1/2$, the normalized integral over the circle
equals the integral over $[0,1/2)$ multiplied by $2$. Setting $v=\log(1/u)$
gives $u=e^{-v}$ and $\,\dd u=-e^{-v}\,\dd v$, and hence
\[
  \int_0^{s_0}h_{\beta,\gamma}(u)\,\dd u
  =\int_{e^2}^\infty v^{-\beta}(\log v)^{-\gamma}\,\dd v<\infty,
\]
because $\beta>1$ and $\gamma\ge 0$. Thus the mean is finite,
$B_{\beta,\gamma}$ is a real-valued kernel with mean zero, and
$B_{\beta,\gamma}(-p)=B_{\beta,\gamma}(p)$.

Fix $c>0$. As $v\to\infty$,
\[
  \log\frac{h_{\beta,\gamma}(e^{-v})}{c}
  =v-\beta\log v-\gamma\log\log v-\log c.
\]
Each of the last three terms, divided by $v$, tends to zero. Therefore,
for sufficiently large $v$,
$\frac12 v\le\log(e+h_{\beta,\gamma}(e^{-v})/c)\le 2v$.
The integrand is bounded on the remaining finite closed interval, and
consequently
\[
  \int_0^{s_0}\Phi_\alpha(h_{\beta,\gamma}(u)/c)\,\dd u<\infty
  \quad\Longleftrightarrow\quad
  \int_{e^2}^\infty v^{\alpha-\beta}(\log v)^{-\gamma}\,\dd v<\infty.
\]

\point{2}{The critical exponents and the two reverse non-inclusions}
Setting $w=\log v$, the integral on the right becomes
\[
  \int_2^\infty e^{(1+\alpha-\beta)w}w^{-\gamma}\,\dd w.
\]
When $1+\alpha-\beta<0$, exponential decay ensures convergence.
When $1+\alpha-\beta>0$, the integrand tends to infinity and the integral
diverges. When $1+\alpha-\beta=0$, what remains is
$\int_2^\infty w^{-\gamma}\,\dd w$, which converges exactly when $\gamma>1$.
Subtracting the mean does not change membership in $\mathcal Z_\alpha$,
and therefore
\[
  B_{\beta,\gamma}\in\mathcal Z_\alpha
  \quad\Longleftrightarrow\quad
  \beta>1+\alpha\quad\text{or}\quad(\beta=1+\alpha,\ \gamma>1).
\]
To determine membership in $H^1$, first add the mean back, apply the
absolute-value criterion stated in Section~\ref{sec:1} to the nonnegative
$h_{\beta,\gamma}$, and then set $\alpha=1$, obtaining
\[
  B_{\beta,\gamma}\in H^1(S^1)
  \quad\Longleftrightarrow\quad
  \beta>2\quad\text{or}\quad(\beta=2,\ \gamma>1).
\]
In particular, take $G=B_{2,0}$. Since $2>1+\alpha$ for every
$0\le\alpha<1$, we have $G\in\mathcal Z_\alpha$. At $\alpha=1$, the values
$\beta=2$ and $\gamma=0$ do not satisfy the critical convergence condition,
so $G\notin H^1$. This
proves the second part of \eqref{eq:1.3} and also gives $H^1\subsetneq L^1$.
Together with $F$ from the previous subsection, for every $0<\alpha<1$ we
have simultaneously
\[
  F\in H^1\setminus\mathcal Z_\alpha,\qquad
  G\in\mathcal Z_\alpha\setminus H^1.
\]

\subsection{Failure of Weak-Type \texorpdfstring{$(1,1)$}{(1,1)} Boundedness for a Subcritical Kernel}\label{subsec:5.3}

We now construct the kernel $H$ in \eqref{eq:1.4}. Let $a=e^{-4}$, and
define on $(-1/2,1/2]$
\begin{equation}\label{eq:5.3}
  g(u)=\frac{\ind_{\{0<|u|<a\}}(u)}{|u|[\log(1/|u|)]^{3/2}},\qquad
  H(\vartheta(u))=\omega(u):=g(u)-2.
\end{equation}
Here $H$ is a real-valued even function. We verify in turn its integrability,
its membership in Hardy spaces, a quantitative lower bound for the squared
multiplier, the failure of weak-type $(1,1)$ boundedness, and the precise
threshold of logarithmic integrability.

\point{1}{Integrability and membership in Hardy spaces}
The substitution $t=\log(1/u)$ gives
\[
  \int_{\mathbb T}g(u)\,\dd u
  =2\int_0^a\frac{\,\dd u}{u[\log(1/u)]^{3/2}}
  =2\int_4^\infty t^{-3/2}\,\dd t=2.
\]
Consequently, $\int_{S^1}H\,\dd\sigma=\int_{\mathbb T}\omega(u)\,\dd u=0$,
and $\|\omega\|_1\le\|g\|_1+2=4$.

To establish membership in $H^p$, write $\mathbb T=\mathbb R/\mathbb Z$.
The Poisson kernel on the circle is
\[
  P_r(u)=\frac{1-r^2}{1-2r\cos(2\pi u)+r^2},\qquad 0\le r<1.
\]
For an integrable function $F$, define the radial and nontangential
Poisson maximal functions by
\[
  N^+F(u)=\sup_{0\le r<1}|(P_r*F)(u)|,\qquad
  N_{\mathcal P}F(u)
  =\sup_{\substack{0\le r<1\\d_{\mathbb T}(u,v)\le 1-r}}|(P_r*F)(v)|,
\]
where $d_{\mathbb T}$ denotes the circular distance. Here we use the
real-variable Hardy spaces, in which $F\in H^p(\mathbb T)$ is characterized
by $N_{\mathcal P}F\in L^p(\mathbb T)$. When $0<p<1$, $L^1(\mathbb T)$
embeds continuously into $H^p(\mathbb T)$. Indeed, dyadic integration
with respect to circular distance gives
$N_{\mathcal P}F\lesssim M_{\mathbb T}F$, where $M_{\mathbb T}$ is the
Hardy--Littlewood maximal operator on the circle. Combining its weak-type
$(1,1)$ estimate with the fact that the circle has total measure $1$ gives
\[
  \sigma\{N_{\mathcal P}F>\lambda\}
  \lesssim\min\left\{1,\frac{\|F\|_1}{\lambda}\right\}.
\]
Estimating the parts with $0<\lambda\le\|F\|_1$ and the remaining part
separately in the distribution-function integral formula yields
$\|N_{\mathcal P}F\|_p\lesssim_p\|F\|_1$. Hence $\omega\in H^p(\mathbb T)$
for every $0<p<1$.

We next exclude $H^1$. Take $0<s<a$ and set $r=1-s$. When $|v|<s$,
we have $|s-v|\le 2s$, and therefore
\begin{equation}\label{eq:5.4}
  P_{1-s}(s-v)\ge\frac{s}{s^2+4\pi^2(s-v)^2}
  \ge\frac{1}{(1+16\pi^2)s}.
\end{equation}
On the other hand,
\[
  \int_{|v|<s}g(v)\,\dd v
  =2\int_0^s\frac{\,\dd v}{v[\log(1/v)]^{3/2}}
  =\frac{4}{\sqrt{\log(1/s)}}.
\]
By $g\ge 0$, \eqref{eq:5.4}, and $P_r*2=2$,
\[
  (P_{1-s}*\omega)(s)
  \ge\frac{4}{(1+16\pi^2)s\sqrt{\log(1/s)}}-2.
\]
The first term on the right tends to infinity as $s\downarrow 0$, so
there exists $s_0\in(0,a)$ such that
\[
  N^+\omega(s)\ge\frac{2}{(1+16\pi^2)s\sqrt{\log(1/s)}}
  \qquad(0<s<s_0).
\]
Thus
\[
  \int_{\mathbb T}N^+\omega(s)\,\dd s
  \gtrsim\int_0^{s_0}\frac{\,\dd s}{s\sqrt{\log(1/s)}}
  =\int_{\log(1/s_0)}^\infty t^{-1/2}\,\dd t=\infty.
\]
Since $N_{\mathcal P}\omega\ge N^+\omega$, we have
$\omega\notin H^1(\mathbb T)$. This proves that
\[
  H\in\bigcap_{0<p<1}H^p(S^1),\qquad H\notin H^1(S^1).
\]

\point{2}{A lower bound for the squared multiplier along the vertical frequency direction}
Set
\[
  \Phi(z)=\int_0^1 e^{-2\pi izv}\,\dd v,\qquad
  \operatorname{sinc} z=\frac{\sin z}{z}\ (z\ne 0),\quad
  \operatorname{sinc} 0=1.
\]
Since $\omega$ is even and $\sin 2\pi u$ is odd, the imaginary part of the
angular integral vanishes. Define the real-valued multiplier
\begin{equation}\label{eq:5.5}
  m(s)=\int_{\mathbb T}\omega(u)\Phi(s\sin 2\pi u)\,\dd u
      =\int_{\mathbb T}\omega(u)\operatorname{sinc}(2\pi s\sin 2\pi u)\,\dd u.
\end{equation}
In particular, $|m(s)|\le\|\omega\|_1$. We now prove that there exist
$T>1$ and $c>0$ such that
\begin{equation}\label{eq:5.6}
  m(s)\ge\frac{c}{\sqrt{\log s}}\qquad(s\ge T).
\end{equation}

Take $c_0=1/(8\pi)$ and $L=\log(s/c_0)$. Below, we take $s$ sufficiently
large to ensure that $c_0/s\le a$ and $L\ge 4$. Decompose \eqref{eq:5.5} as
\[
  m(s)=G_0(s)+G_1(s)-2B(s),
\]
where
\[
  \begin{aligned}
    G_0(s)&=\int_{|u|<c_0/s}g(u)\operatorname{sinc}(2\pi s\sin 2\pi u)\,\dd u,\\
    G_1(s)&=\int_{c_0/s\le |u|<a}g(u)\operatorname{sinc}(2\pi s\sin 2\pi u)\,\dd u,\\
    B(s)&=\int_{\mathbb T}\operatorname{sinc}(2\pi s\sin 2\pi u)\,\dd u.
  \end{aligned}
\]
When $|u|\le c_0/s$, we have $|2\pi s\sin 2\pi u|\le 4\pi^2s|u|\le\pi/2$,
and $\operatorname{sinc} z\ge 2/\pi$ for $|z|\le\pi/2$. Therefore,
\[
  G_0(s)\ge\frac{2}{\pi}\int_{|u|<c_0/s}g(u)\,\dd u
         =\frac{8}{\pi\sqrt L}.
\]
On $0<|u|<a$, we have $|\sin 2\pi u|\ge 4|u|$. Using also
$|\operatorname{sinc} z|\le\min\{1,1/|z|\}$, we obtain
\[
  \begin{aligned}
    |G_1(s)|&\le\frac{1}{4\pi s}\int_{c_0/s}^a
                   \frac{\,\dd u}{u^2[\log(1/u)]^{3/2}}
             =\frac{1}{4\pi s}\int_4^L e^v v^{-3/2}\,\dd v\\
            &\le\frac{16}{5L^{3/2}}.
  \end{aligned}
\]
The last step uses the inequality, valid for $v\ge 4$,
\[
  \frac{\,\dd}{\,\dd v}(e^v v^{-3/2})
  =\left(1-\frac{3}{2v}\right)e^v v^{-3/2}
  \ge\frac58 e^v v^{-3/2},
\]
and $e^L=s/c_0$. By the symmetry of the four quarter-periods, when
$s\ge 1/(2\pi)$, splitting the integral at $u=1/(8\pi s)$ also gives
\[
  |B(s)|\le 4\int_0^{1/4}\min\left\{1,\frac{1}{8\pi su}\right\}\,\dd u
  \le\frac{1+\log(2\pi s)}{2\pi s}.
\]
Combining these three terms gives
\begin{equation}\label{eq:5.7}
  m(s)\ge\frac{8}{\pi\sqrt L}-\frac{16}{5L^{3/2}}
         -\frac{1+\log(2\pi s)}{\pi s}.
\end{equation}
Here $L=\log s+\log(8\pi)$, so $L/\log s\to 1$; the ratios of both the
second and third terms on the right to the first term tend to zero.
Thus, taking $T>1$ sufficiently large yields \eqref{eq:5.6}.

For integers $N>T$, write
\begin{equation}\label{eq:5.8}
  D_N=\left(\int_T^N|m(s)|^2\frac{\,\dd s}{s}\right)^{1/2}.
\end{equation}
Since $|m(s)|\le\|\omega\|_1$, each $D_N$ is finite, while \eqref{eq:5.6} gives
\begin{equation}\label{eq:5.9}
  D_N^2\ge c^2\int_T^N\frac{\,\dd s}{s\log s}
  =c^2(\log\log N-\log\log T)\longrightarrow\infty.
\end{equation}

\point{3}{Test functions with fixed support and failure of the weak-type bound}
For integers $N>T$, let
\begin{equation}\label{eq:5.10}
  f_N(x)=\cos(2\pi N x_2)\ind_{[-2,2]^2}(x).
\end{equation}
These functions are real-valued, bounded, and integrable, and satisfy
$\|f_N\|_{L^1(\mathbb R^2)}=32/\pi\le 16$. When $x\in[-1,1]^2$,
$0<t<1$, $0\le v\le 1$, and $\theta\in S^1$, we have
$x-tv\theta\in[-2,2]^2$, so the truncation does not affect any sampling
point. Expanding the cosine difference formula and using reflection
symmetry about $u=0$, the second angular integral involving the sine
vanishes. Thus \eqref{eq:5.5} gives the exact identity
\begin{equation}\label{eq:5.11}
  A_t^H f_N(x)=\cos(2\pi N x_2)m(Nt),\qquad
  x\in[-1,1]^2,\quad 0<t<1.
\end{equation}

Retaining only $T/N<t<1$ in the definition of the Marcinkiewicz integral
and making the substitution $s=Nt$, we obtain from \eqref{eq:5.11} and
\eqref{eq:5.8}
\[
  \mu_H f_N(x)^2\ge|\cos(2\pi N x_2)|^2D_N^2,\qquad x\in[-1,1]^2.
\]
Set
\[
  E_N=\{x\in[-1,1]^2:|\cos(2\pi N x_2)|\ge 1/2\}.
\]
Within each full period of the cosine, the portion satisfying
$|\cos|\ge 1/2$ occupies $1/3$ of the period length. The interval
$[-1,1]$ contains exactly $2N$ periods, so $|E_N|=4/3$, and
\[
  \mu_H f_N(x)\ge\frac{D_N}{2}\qquad(x\in E_N).
\]
Taking the level $\lambda=D_N/4$ gives
\[
  \|\mu_H f_N\|_{1,\infty}\ge\frac{D_N}{4}|E_N|=\frac{D_N}{3}.
\]
Combining $\|f_N\|_1\le 16$ with \eqref{eq:5.9} yields
\begin{equation}\label{eq:5.12}
  \frac{\|\mu_H f_N\|_{L^{1,\infty}(\mathbb R^2)}}{\|f_N\|_{L^1(\mathbb R^2)}}
  \ge\frac{D_N}{48}\longrightarrow\infty.
\end{equation}
This directly excludes any finite weak-type $(1,1)$ constant, so $\mu_H$
is not weakly $(1,1)$ bounded.

\point{4}{The precise threshold of logarithmic integrability}
The only point that needs to be examined is the neighborhood of $u=0$.
Take $\delta\in(0,a)$ sufficiently small that $g(u)\ge 4$ for
$0<|u|<\delta$. Then $\omega=g-2>0$, and
\[
  \frac12 g(u)\le|\omega(u)|\le g(u).
\]
Let $t=\log(1/|u|)$. For every fixed $\lambda>0$,
\[
  \log\left(e+\frac{|\omega(u)|}{\lambda}\right)
  =t-\frac32\log t-\log\lambda+o(1)\sim t
  \qquad(u\to 0).
\]
Therefore, for $\Phi_\alpha$ defined in Section~\ref{sec:1}, on
$0<|u|<\delta$ we have
\begin{equation}\label{eq:5.13}
  \Phi_\alpha\left(\frac{|\omega(u)|}{\lambda}\right)
  \asymp_{\alpha,\lambda}\frac{1}{|u|[\log(1/|u|)]^{3/2-\alpha}}.
\end{equation}
Away from the singularity, $\omega$ is bounded, so finiteness of the
corresponding modular integral is determined by the model integral.
The substitution $t=\log(1/u)$ gives
\begin{equation}\label{eq:5.14}
  \int_0^\delta\frac{\,\dd u}{u[\log(1/u)]^{3/2-\alpha}}
  =\int_{\log(1/\delta)}^\infty t^{\alpha-3/2}\,\dd t,
\end{equation}
and the right-hand side is finite if and only if $\alpha<1/2$.

When $\alpha\ge 1/2$, \eqref{eq:5.13} and \eqref{eq:5.14} show that the
modular integral diverges for every finite $\lambda>0$, and hence
$\|H\|_{\mathcal Z_\alpha}=\infty$. When $0\le\alpha<1/2$,
$I_\alpha:=\int_{\mathbb T}\Phi_\alpha(|\omega|)\,\dd u<\infty$.
For $\lambda\ge 1$, we have $\Phi_\alpha(t/\lambda)\le\lambda^{-1}\Phi_\alpha(t)$,
so choosing $\lambda\ge\max\{1,I_\alpha\}$ makes the modular integral at
most $1$. Thus, under the definition of the Luxemburg norm, we still have
\[
  H\in\mathcal Z_\alpha(S^1)\quad\Longleftrightarrow\quad
  0\le\alpha<\frac12.
\]
In particular,
\[
  H\in\bigcap_{0<q<1/2}L(\log L)^q(S^1),\qquad H\notin L(\log L)^{1/2}(S^1).
\]
Combining the preceding Hardy-space membership with \eqref{eq:5.12}, this $H$
satisfies \eqref{eq:1.4}, and $\mu_H$ is not weakly $(1,1)$ bounded.\hfill\qedsymbol

\vspace{1em}
\noindent\textbf{Declaration of AI use:}
During the preparation of this manuscript, the authors used GPT-6 Astra to assist
with mathematical computations, checking of parts of the proofs, and language
editing. The authors take full responsibility for the mathematical arguments
and the final content of the manuscript.

\medskip
\noindent\textbf{Acknowledgments:}
The authors were partially supported by the National Natural Science Foundation
of China under Grant No. 12571109 (J. Chen and D. Fan), Grant Nos. 12525105
and 12371092 (Y. Chen), Grant No. 12371105 (D. Fan), and by the National Key R\&D
Program of China under Grant No. 2022YFA1005703 (J. Chen and D. Fan).

\bigskip
\begingroup
\makeatletter
\renewcommand{\@biblabel}[1]{[#1]\hfill}
\makeatother

\endgroup

\vspace{1.2em}
\noindent Jiecheng Chen, School of Mathematical Sciences, Zhejiang Normal University,
Jinhua 321004, China.\\
Email address: \email{jcchen@zjnu.edu.cn}.

\vspace{0.8em}
\noindent Yanping Chen, Department of Mathematics, Northeastern University,
Shenyang 110004, China.\\
Email address: \email{yanpingch@126.com}.

\vspace{0.8em}
\noindent Dashan Fan, Department of Mathematical Sciences, University of Wisconsin--Milwaukee,
Milwaukee, WI 53211, USA.\\
Email address: \email{fan@uwm.edu}.

\vspace{0.8em}
\noindent Zhengyang Ji, Department of Mathematics, Northeastern University,
Shenyang 110004, China.\\
Email address: \email{zhengyang.ji.zjut@gmail.com}.

\end{document}